\documentclass[10pt, reqno]{amsart}                  
\usepackage{indentfirst}       
\usepackage{amsmath,amssymb,latexsym,esint,cite,mathrsfs}
\usepackage{verbatim,wasysym} 
\usepackage[left=2.4cm,right=2.4cm,top=2.6cm,bottom=2.6cm]{geometry}
\usepackage{tikz,enumitem,graphicx, subfig, microtype, color}
\usepackage{epic,eepic}
\usepackage[colorlinks=true,urlcolor=blue,    citecolor=red,linkcolor=blue,
linktocpage,pdfpagelabels,  bookmarksnumbered,bookmarksopen]{hyperref}
\usepackage[english]{babel}
\usepackage{physics}

\usepackage[T1]{fontenc}
\numberwithin{equation}{section}
\newtheorem{theorem}{Theorem}[section]
\newtheorem{lemma}[theorem]{Lemma}
\newtheorem{proposition}[theorem]{Proposition}
\newtheorem{corollary}[theorem]{Corollary}
\theoremstyle{definition}
\newtheorem*{example}{Example}
\newtheorem{definition}[theorem]{Definition}
\theoremstyle{remark}

\newtheorem*{remark*}{Remark}
\newcommand{\R}{\mathbb R}
\newcommand{\Om}{\Omega}
\newcommand{\eps}{\varepsilon}
\DeclareMathOperator{\diver}{div}

\def\Om {\Omega}

\begin{document}
	\title[RMEMS equations involving the $p$-Laplacian]
	{Regularity of stable and extremal solutions\\ to MEMS equations involving the $p$-Laplacian}     
	
	\author[S.\ Zhang, T.\ Zhong, 
	J.\ Wang, J.\ Chen]{\large $\mathrm{Shuijin~Zhang}$$^{\ast}$,~$\mathrm{Tao~Zhong}$,~$\mathrm{Jialin~Wang}$,~$\mathrm{Jianbin~Chen}$}
	\address{Department of Mathematics,
		Gannan Normal University,
		Ganzhou, Jiangxi 341000,
		People's Republic of China}

	\email{zhangshuijin@gnnu.edu.cn (S. Zhang)}
	\email{1260701004@gnnu.edu.cn (T. Zhong)}
	\email{wangjialin@gnnu.edu.cn (J. Wang)}
	\email{1260701013@gnnu.edu.cn (J. Chen)}
	
	\thanks{\textsuperscript{*}Corresponding author:
		Shuijin Zhang
		(\texttt{zhangshuijin@gnnu.edu.cn})}

	\subjclass[2020]{Primary 35R11, 35B65;
		Secondary 35J61, 35J75}
	\keywords{p-Laplacian; MEMS; stable solutions;
		extremal solutions; regularity.}

\maketitle
\begin{abstract}
In this paper, we study stable solutions of the MEMS equation
\[
-\Delta_p u=\lambda f(u),\qquad 0\le u<1\quad\text{in }\Omega\subset\mathbb R^n,
\]
where $n\ge2$, $p>1$, $\lambda>0$, and $f\in C^1([0,1))$ is nonnegative and singular at $1$.
Suppose first that $\int_0^1 f(t)\dd t=\infty$ and that $f$ is nondecreasing and of class $C^2$. Under a Crandall--Rabinowitz growth condition on $f$, we prove that regular stable solutions stay uniformly below $1$ on compact subsets of $\Omega$ for $p\ge2$ and for dimensions below an explicit bound. If $f$ is also convex, the same dimension bound gives a uniform estimate up to the boundary for all $p>1$ on smooth bounded domains with zero Dirichlet data. 
In a ball, we can drop the growth condition for decreasing radial solutions when $2\le n<2+2(1+\sqrt p)/(p-1)$. For positive, nondecreasing and convex $f$, this yields regularity of the extremal solution along a stable minimal branch.
Finally, for nonlinearities of finite positive lower logarithmic order, we obtain weighted Dirichlet estimates and, for $p\ge2$, interior estimates even when $\int_0^1 f(t)\dd t<\infty$.
\end{abstract}

\section{Introduction}
We consider the Dirichlet problem
\begin{equation}\label{eq:model}
\begin{cases}
-\Delta_pu=\lambda f(u)&\text{in }\Om\subset\R^n,\\
0\leq u<1&\text{in }\Om,\\
u=0&\text{on }\partial\Om,
\end{cases}\qquad p>1,\quad\lambda>0,
\end{equation}
where $\Omega$ is a domain in $\mathbb R^n$ and $n\ge2$. For interior estimates we impose no boundary condition. We first consider nonnegative reactions $f$ for which
\begin{equation}\label{eq:F}
F(t):=\int_0^t f(\tau)\dd\tau,\qquad F(1):=\lim_{t\uparrow1}F(t)=+\infty.
\end{equation}
Each regular solution stays below one on compact subsets. We ask when the same bound holds for a whole family of stable solutions. More precisely, we seek an estimate of the form
\begin{equation}\label{eq:gap}
\sup_D u\le 1-\delta
\end{equation}
with $\delta>0$ independent of the solution. Here $D$ is an interior ball or, in the Dirichlet problem, the whole domain.

In the electrostatic MEMS model, $1-u$ measures the gap between the membrane and a fixed plate, and $f(t)=(1-t)^{-2}$ \cite{EGG}. A continuous membrane can touch the plate at a single point. To rule out contact, it suffices to bound the primitive of the force. Indeed,
\[
 F(t)=\frac{1}{1-t}-1,\qquad
 F(u)\le C\quad\Longleftrightarrow\quad 1-u\ge\frac{1}{1+C}.
\]
The same implication holds for every $f$ satisfying \eqref{eq:F}. Once we know an upper bound for $F(u)$, we can choose $\delta$ in \eqref{eq:gap} using only that bound and $F$.

A natural example is the branch of minimal solutions of a nonlinear Dirichlet problem \cite{CR,MP,BV,Nedev}. As $\lambda$ increases to its extremal value, the maximum of the minimal solution may approach one. In that case the displacements remain bounded while the forces become arbitrarily large. A bound of the form \eqref{eq:gap} along the branch excludes this possibility.

For semilinear equations with nonlinearities defined on $\mathbb R$, Cabr\'e, Figalli, Ros-Oton and Serra \cite{CFRS} proved regularity of stable solutions up to dimension nine. See also \cite{Dupaigne,Cabre2010} and, for the $p$-Laplacian, \cite{CabreSanchon,CSGeom,CMS}. For singular reactions, we refer to \cite{Luo,CES,pMEMS} for existence, stability and regularity results.   

Two approaches to the MEMS problem for the Laplacian motivate our work. Bruera and Cabr\'e \cite{BC} impose a growth condition on $f$ near one. Peng and Villegas \cite{PV} use radial symmetry. We examine how the dimension bounds in these two approaches depend on $p$.

The following example explains the dimension bound in the radial case. In $B_1$ the function $u_s(x)=1-|x|$ satisfies
\[
 -\Delta_p u_s=\frac{n-1}{|x|}=\frac{n-1}{1-u_s}
\]
weakly for every $p>1$. It reaches one at the origin. Since $|\nabla u_s|=1$ away from zero, stability against radial perturbations supported in annuli reduces to
\[
 (n-1)\int_0^1 r^{n-3}\xi^2\dd r
 \le (p-1)\int_0^1 r^{n-1}|\xi'|^2\dd r .
\]
By the sharp Hardy inequality, this holds precisely when
$(p-1)(n-2)^2\ge4(n-1)$. Section~\ref{sec:proof3} proves this assertion and explains the scope of the example. Our radial estimate holds under the reverse strict inequality.

\subsection{Stable solutions and the first two estimates}
We first specify the meaning of stability. The distinction between the ranges $p\ge2$ and $1<p<2$ concerns the behavior of the second variation at critical points.
We use $\Delta_p u=\diver(|\nabla u|^{p-2}\nabla u)$. For $\psi\in C_c^\infty(\Om)$ the weak equation is
\begin{equation}\label{eq:weak}
\int_\Om |\nabla u|^{p-2}\nabla u\cdot\nabla\psi
=\lambda\int_\Om f(u)\psi.
\end{equation}
We call a solution regular if it is locally $C^{1,\alpha}$ and stays strictly below one on each compact subset. In the global problem we require both properties up to the boundary. For a fixed regular solution we may therefore use compositions with $f$ as test functions on the sets in question. Our estimates must be independent of how close that solution comes to one.

At $z\neq0$, differentiating $|z|^p/p$ twice gives
\[
D_z(|z|^p/p)=|z|^{p-2}z,\qquad D_z^2(|z|^p/p)=|z|^{p-2}I+(p-2)|z|^{p-4}z\otimes z.
\]
Set $A_u=|\nabla u|^{p-2}I+(p-2)|\nabla u|^{p-4}\nabla u\otimes\nabla u$. The second variation of $\int|\nabla v|^p/p-\lambda F(v)$ is
\begin{equation}\label{eq:Q}
Q_u(\xi)=\int A_u\nabla\xi\cdot\nabla\xi-\lambda\int f'(u)\xi^2.
\end{equation}
The gradient-direction eigenvalue is $(p-1)|\nabla u|^{p-2}$, and the remaining eigenvalues are $|\nabla u|^{p-2}$. Hence
\begin{equation}\label{eq:eigen}
\min\{1,p-1\}|\nabla u|^{p-2}|z|^2\leq A_uz\cdot z\leq\max\{1,p-1\}|\nabla u|^{p-2}|z|^2.
\end{equation}
For $p=2$, $A_u=I$; for $p>2$ its continuous value at zero gradient is zero.

\begin{definition}[Stability and the test classes]\label{def:stable}
\emph{Full stability.} For $p\geq2$, stability means $Q_u(\xi)\geq0$ on compactly supported tests, extended by finite-energy approximation to the tests below. Boundary-vanishing tests are permitted in the global problem. For $1<p<2$, use the weighted admissible framework of \cite{CES,CabreSanchon}.
\par\emph{Composition stability.} In the Dirichlet problem the relevant condition, for $h\in C^1([0,1))$ with $h(0)=0$, is
\begin{equation}\label{eq:compositionstable}
\lambda\int f'(u)h(u)^2\leq(p-1)\int h'(u)^2|\nabla u|^p.
\end{equation}
For the global proof, this inequality for its stated compositions is itself a sufficient stability hypothesis. We do not assign a finite matrix to $|0|^{p-2}$ when $p<2$.

\emph{Radial stability.} For $v'(r)<0$ on $0<r<1$, radial stability means
\begin{equation}\label{eq:radialstable}
\lambda\int_0^1 f'(v)\xi^2r^{n-1}\dd r\leq(p-1)\int_0^1|v'|^{p-2}\xi'^2r^{n-1}\dd r
\end{equation}
for tests supported in $(0,1)$. Tests may be taken in $C_c^1(0,1)$ since the coefficients are bounded on each closed interior annulus. This is the stability assumption in the radial argument. Neither this condition nor composition stability alone is used to justify the spatially localized tests.
\end{definition}
Indeed $\nabla h(u)=h'(u)\nabla u$ and $A_u\nabla u=(p-1)|\nabla u|^{p-2}\nabla u$, proving the exact coefficient in \eqref{eq:compositionstable}. Its right integrand is finite for the fixed regular solution. Weighted admissibility when $p<2$ remains an explicit hypothesis.

The first two results use the following Crandall--Rabinowitz (CR) condition.
For a nondecreasing singular $C^2$ reaction assume $f'>0$ sufficiently near $1$ and
\begin{equation}\label{eq:CR}
\underline\gamma:=\liminf_{t\uparrow1}\frac{f(t)f''(t)}{f'(t)^2}>1.
\end{equation}
This is equivalent to concavity of $f^{-\theta}$ near $1$ for some $\theta>0$, because
\[
(f^{-\theta})''=-\theta f^{-\theta-2}\bigl(ff''-(1+\theta)(f')^2\bigr).
\]
For $f=(1-t)^{-q}$, $f'=q(1-t)^{-q-1}$, $f''=q(q+1)(1-t)^{-q-2}$, so $ff''/(f')^2=1+1/q$. The no-CR results below assume no such quotient bound.
Define
\begin{equation}\label{eq:R}
\mathcal R_p(\gamma)=\gamma+\frac{2}{p-1}\left(1+\sqrt{1+(p-1)(\gamma-1)}\right),
\qquad \mathcal D_p=2+\frac{2(1+\sqrt p)}{p-1}.
\end{equation}

For the first two results define
\begin{equation}\label{eq:newrange}
\begin{aligned}
K_p(\gamma)&=\frac{2}{p-1}\left(1+\sqrt{1+(p-1)(\gamma-1)}\right),\\
\mathcal N_p(\gamma)&=2+K_p(\gamma).
\end{aligned}
\end{equation}
In fact $1<\underline\gamma\le2$. Otherwise choose $2<\sigma<\underline\gamma$.
Monotonicity of $f'/f^\sigma$ near one yields $f'\ge c f^\sigma$ there.
Integration from $t$ to one gives $f(t)^{1-\sigma}\ge c(\sigma-1)(1-t)$,
so $f(t)\le C(1-t)^{-1/(\sigma-1)}$, contradicting \eqref{eq:F}.
Consequently
\[
\mathcal N_p(\underline\gamma)-\mathcal R_p(\underline\gamma)
=2-\underline\gamma\ge0 .
\]
The two ranges of $p$ lead to the same dimension bound by different arguments. For $p\ge2$ we estimate the gradient of a power of the reaction. For $1<p<2$ we estimate the measure of its level sets.
Our first estimate is local. The constant is independent of the gap of the individual solution on compact subsets.
\begin{theorem}[Interior separation under CR]\label{thm:interior}
Let $p\geq2$, $n\geq2$, and let $0\leq f\in C^2([0,1))$ be nondecreasing, with $F(1)=\infty$ and \eqref{eq:CR}. Assume
\begin{equation}\label{eq:CRrange}
n<\mathcal N_p(\underline\gamma).
\end{equation}
Every regular stable solution of $-\Delta_pu=f(u)$ in $B_1$, $0\leq u<1$, satisfies
\begin{equation}\label{eq:interiorconclusion}
\|F(u)\|_{L^\infty(B_{1/2})}\leq C,\qquad \sup_{B_{1/2}}u\leq b<1.
\end{equation}
Here $C$ and $b<1$ depend only on $n,p,f$; no boundary condition is imposed.
\end{theorem}
The conclusion passes to local pointwise limits. For $-\Delta_pu=\lambda f(u)$ it holds uniformly on $0<\lambda_0\leq\lambda\leq\lambda_1$, with additional dependence on these bounds. The exponent range is sufficient and may be nonoptimal.

With zero boundary data, we can test directly with functions of $u$ that vanish at zero. We then avoid differentiating a cutoff. The argument also works for $1<p<2$, and the estimate remains uniform as $\lambda$ decreases to zero.
\begin{theorem}[Global zero-Dirichlet separation under CR]\label{thm:global}
Let $p>1$, $n\geq2$, and let $\Om$ be bounded and smooth. Suppose $0\leq f\in C^2([0,1))$ is nondecreasing and convex, $F(1)=\infty$, and \eqref{eq:CR} holds. Under \eqref{eq:CRrange}, every regular stable solution of \eqref{eq:model}, $0<\lambda\leq\lambda_1$, satisfies
\begin{equation}\label{eq:globalconclusion}
\|F(u)\|_\infty\leq C,\qquad\|u\|_\infty\leq b<1,
\end{equation}
where $C$ and $b<1$ depend only on $\Om,p,f,\lambda_1$.
\end{theorem}
The estimate passes to an increasing branch of stable regular solutions with a finite positive endpoint. For $1<p<2$ the convex composition argument uses convexity only near one, where it also follows from the CR condition.

\subsection{Radial solutions and the extremal limit}
For $p=2$, \eqref{eq:newrange} gives $4+2\sqrt{\underline\gamma}$, in agreement with the dimension range of \cite{BC} under our assumptions. For instance, $q=2$ gives $4+\sqrt6$, so the estimate holds for $n\le6$. Our constants may depend on $f$, and we do not claim the normalized $L^1$ estimate of \cite{BC}.

For $p\ge2$ we have $\mathcal N_p(2)=\mathcal D_p$ and $\mathcal N_p(\gamma)<\mathcal D_p$ when $1<\gamma<2$. In a ball we can reach the range $n<\mathcal D_p$ for radial solutions without imposing any condition on $\gamma$.
Following \cite{CabreCapella,Villegas,CCS,NV}, we work with the radial derivative. The treatment of the origin depends on whether the solution is already known to be regular there.
The zero-origin-flux requirement for punctured radial solutions is
\begin{equation}\label{eq:zeroflux}
\lim_{r\downarrow0}r^{n-1}|v'(r)|^{p-2}v'(r)=0.
\end{equation}
It excludes a point source; boundedness alone does not imply it for $p>n$. Finite radial energy means $\int_0^1|v'|^p r^{n-1}\dd r<\infty$.

\begin{definition}[Radial solution class]\label{def:radialclass}
An admissible radial solution is $u(x)=v(|x|)$ with $v(1)=0$, $0\leq v\leq1$, in one of the following classes:
\begin{enumerate}
\item a regular radially stable solution with $v'<0$ for $0<r<1$;
\item for $n\geq p$, a radially stable energy solution $u\in W^{1,p}(B_1)$, classical on closed annuli, with $v'<0$, $v(r)<1$ for $r>0$, and \eqref{eq:zeroflux}.
\end{enumerate}
The zero solution is included when $f(0)=0$. The second class includes its origin-flux hypothesis explicitly; no assertion is made here for all nonapproximable punctured energy solutions when $p>n$.
\end{definition}

For a decreasing radial solution, the maximum occurs at the center. The next theorem relates this maximum to the slope at the boundary. We use monotonicity of $f$ only to bound the slope independently of the solution.
\begin{theorem}[Stable radial solutions without CR]\label{thm:radial}
Let $p>1$, $n\geq2$, and let $0\leq f\in C^1([0,1))$ satisfy $F(1)=\infty$. Normalize $\lambda=1$, so that $-\Delta_p u=f(u)$ in $B_1$ with zero boundary data. Let $u(x)=v(|x|)$ belong to the radial class in Definition~\ref{def:radialclass}. If
\begin{equation}\label{eq:radialrange}
(p-1)(n-2)^2<4(n-1),\quad\text{equivalently}\quad 2\leq n<\mathcal D_p,
\end{equation}
then $\|u\|_\infty<1$ and
\begin{equation}\label{eq:radialbound}
\frac{p-1}{p}|v'(1)|^p\leq F(\|u\|_\infty)\leq C_{n,p}|v'(1)|^p.
\end{equation}
If $f$ is nondecreasing, also
\begin{equation}\label{eq:universal}
|v'(1)|\leq\frac p{p-1},\qquad F(\|u\|_\infty)\leq C_{n,p}\left(\frac p{p-1}\right)^p.
\end{equation}
\end{theorem}
For a fixed $\lambda>0$ replace $f$ by $\lambda f$ and $F$ by $\lambda F$ in both estimates. For a common reaction at $\lambda=1$, bounded boundary slopes give uniform separation along increasing families of regular radial solutions, including when $p>n$. For punctured energy solutions the direct proof requires $n\ge p$ and zero origin flux.

To apply the preceding theorem to an extremal solution, we specify which properties of the branch we assume.
\begin{definition}[Minimal branch and extremal limit]\label{def:branch}
An admissible minimal branch in $B_1$ consists of a number $0<\lambda^*<\infty$ and regular solutions $u_\lambda$ of \eqref{eq:model}, $0<\lambda<\lambda^*$, such that each $u_\lambda$ is minimal among regular solutions, is stable in Definition~\ref{def:stable}, and the family is pointwise nondecreasing in $\lambda$. Its extremal limit is
\[
u^*(x)=\lim_{\lambda\uparrow\lambda^*}u_\lambda(x).
\]
These are assumptions on the branch, not conclusions inferred from the estimates below. The framework of \cite{CES,pMEMS} supplies the relevant branch theory in its stated setting.
\end{definition}

The factor $\lambda$ in the estimate for $\lambda F(u_\lambda)$ causes no loss near a positive endpoint. This observation gives the radial endpoint result.
\begin{corollary}[Radial extremal regularity without CR]\label{thm:extremal}
Let $p>1$, $n\geq2$, and let $f\in C^1([0,1))$ be positive, nondecreasing, and convex, with $F(1)=\infty$. Let $u^*$ be the extremal limit in $B_1$ of the branch specified in Definition~\ref{def:branch}. If $2\leq n<\mathcal D_p$, then
\begin{equation}\label{eq:extremalbound}
\|u^*\|_\infty<1,
\end{equation}
and $u^*$ is a regular weak solution of \eqref{eq:model} at $\lambda=\lambda^*$. No CR condition is required.
\end{corollary}

When $p=2$ the radial range is $2\le n\le6$. This follows from $\mathcal D_2=4+2\sqrt2$. Corollary~\ref{thm:extremal} concerns an increasing minimal branch whose existence and stability are assumed in Definition~\ref{def:branch}.

\subsection{Weighted equations and reactions of finite logarithmic order}
When we know how fast $f$ grows near one, we can also treat singularities for which $F(1)$ is finite. Our starting point is the result of Castorina, Esposito and Sciunzi \cite[Theorem 1.3]{CES} for the minimal branch. We use their weighted estimates and their test involving a convex power of the reaction \cite[Section 3]{CES}.

Let $\Omega$ be smooth and bounded, $n\ge2$, and let $h\in L^\infty(\Omega)$ be nonnegative with $\mathop{\rm ess\,inf}_K h>0$ for every compact $K\Subset\Omega$. Consider
\begin{equation}\label{eq:weightedP}
 -\Delta_p u=\lambda h(x)f(u),\quad 0\le u<1\quad\text{in }\Omega,
 \qquad u=0\quad\text{on }\partial\Omega .
\end{equation}
Here $h$ denotes a spatial weight. We use $\varphi$ for a scalar test. The only stability assumption needed for this problem is
\begin{equation}\label{eq:weightedS}
 \lambda\int_\Omega h f'(u)\varphi(u)^2
 \le (p-1)\int_\Omega \varphi'(u)^2|\nabla u|^p
 \qquad(\varphi\in C^1([0,1)),\ \varphi(0)=0).
\end{equation}
Throughout this result we assume that $f$ is positive, nondecreasing, $C^1$ on $[0,1)$ and $C^2$ near one, with $f(t)\to\infty$ and $f'>0$ near one. Put
\begin{equation}\label{eq:logorder}
 m=\liminf_{t\uparrow1}\frac{\log f(t)}{\log(1/(1-t))}\in(0,\infty),\qquad
 \gamma=\liminf_{t\uparrow1}\frac{ff''}{(f')^2}>\frac{p-2}{p-1}.
\end{equation}
Assume tail convexity for $1<p<2$. For $p\ge2$ it follows from \eqref{eq:logorder}. Write
\[
 K=K_p(\gamma),\quad B=\frac{mp}{m+p-1},\qquad
 N_0=B(K+\gamma),\qquad N_1=B(K+1+1/m),
\]
where the algebraic formula for $K_p$ in \eqref{eq:newrange} extends to the range in \eqref{eq:logorder}. The inequality $\gamma\le1+1/m$ follows by integrating $f'\ge c f^\sigma$ for $1<\sigma<\gamma$ as above, giving $m\le1/(\sigma-1)$. For $\gamma\le1$ it is immediate.

\begin{theorem}[Weighted separation and finite logarithmic order]\label{thm:weighted}
Assume \eqref{eq:logorder} and the reaction hypotheses above. The following estimates hold without assuming $F(1)=\infty$.
\par\emph{(i) Interior estimate.} Let $p\ge2$ and $0<\lambda_0\le\lambda\le\lambda_1$. Every regular solution of $-\Delta_pu=\lambda f(u)$ in $B_1$ with $0\le u<1$ and full stability satisfies
\[
 \sup_{B_{1/2}}u\le b<1\qquad\text{if } n<N_1 .
\]
No boundary data or ordinary limit in \eqref{eq:logorder} is required.
\par\emph{(ii) Weighted Dirichlet estimate.} All regular solutions of \eqref{eq:weightedP} satisfying \eqref{eq:weightedS} with $0<\lambda\le\lambda_1<\infty$ have a common bound $\|u\|_\infty\le b<1$ provided
\begin{equation}\label{eq:weightedDim}
 n<\begin{cases}
 N_1,&1<p\le2,\\
 N_0,&p>2.
 \end{cases}
\end{equation}
For $p>2$, $n<N_1$ also suffices if either the logarithmic quotient in \eqref{eq:logorder} has a limit or $\mathop{\rm ess\,inf}_\Omega h>0$. The constants may depend on the fixed weight, domain, reaction, dimension, $p$ and the indicated parameter bounds.

\end{theorem}

For the minimal branch, part (ii) gives the dimension range of \cite[Theorem 1.3]{CES}. Indeed, writing $x_-=\max\{-x,0\}$, we have $K+\gamma+(\gamma-1-1/m)_-=K+1+1/m$. To apply the estimate, recall that the minimal solutions in \cite[Theorem 1.2]{CES} are semistable. For each regular solution, $\varphi(u)$ has zero trace, its gradient vanishes on the critical set, and its weighted gradient energy is $\int \varphi'(u)^2|\nabla u|^p<\infty$. Thus $\varphi(u)$ is an admissible test. The positive H\"older continuous weight in \cite{CES} satisfies our local lower bound. Taking $\lambda_1=\lambda^*$ and including $u_0=0$ gives the estimate on the whole branch. For general measurable weights we make no assertion about the existence of such a branch.

The proof of part (ii) adapts the weighted moment and convex composition estimates in \cite[(3.30)--(3.38)]{CES}. In part (i) we have no boundary data. We keep both integrals obtained from the localized tests and choose the radius of the interior ball according to the level at which we truncate $u$.

For $f(t)=(1-t)^{-m}$ with $m>0$, we have $\gamma=1+1/m$, so $N_0=N_1$. For $m=2$ and $p=2$ this gives $n<(14+4\sqrt6)/3$, hence $n\le7$. 
\begin{example}[A change in the admissible integer dimension]\label{ex:integer}
Let $p=33/10$, $L=\log(1/(1-t))$ and
\[
 f(t)=\exp(2L+\sin L).
\]
The logarithmic order is $m=2$, since $(2L+\sin L)/L\to2$. Put $w=2+\cos L$. We have $L'=1/(1-t)$ and
\[
 f'=\frac{fw}{1-t},\quad
 f''=\frac{f(w^2+w-\sin L)}{(1-t)^2},\quad
 \frac{ff''}{(f')^2}=1+\frac{w-\sin L}{w^2}.
\]
In particular $f$ is increasing and convex. Since $w-\sin L\ge2-\sqrt2$ and $w^2\le9$, the lower limit is at least $1+(2-\sqrt2)/9>17/16$. Along $L=\pi/2+2j\pi$ the quotient is $5/4$, so $\gamma\le5/4$. Monotonicity of $K_p$ gives
\[
 N_0\le\frac{66}{43}\left(K_p(5/4)+5/4\right)<4.929,\qquad
 N_1\ge\frac{66}{43}\left(K_p(17/16)+3/2\right)>5.064 .
\]
In dimension five the $N_1$ criterion therefore applies, while the $N_0$ criterion in \cite[Theorem 1.3]{CES} does not. Both criteria are sufficient. The example leaves open what happens above either threshold.
\end{example}

\subsection{Ideas of the proofs}
We begin with the Dirichlet problem, where the choice of tests is simplest. Let $h(0)=0$ and set $H(t)=\int_0^t h'(s)^2\dd s$. Testing stability with $h(u)$ and the equation with $H(u)$ gives
\[
 \int_\Omega f'(u)h(u)^2\le(p-1)\int_\Omega f(u)H(u).
\]
For $g(t)=f(t)+t+1$ we choose $h=g^a-g(0)^a$. The condition \eqref{eq:CR} yields a positive lower bound for the difference of the integrands, up to an additive constant, whenever
\[
 1<\gamma_0<\underline\gamma,\qquad (p-1)a^2<2a-1+\gamma_0 .
\]
This argument gives an integral bound for $g^{2a+\gamma_0}$. For Theorems~\ref{thm:interior} and~\ref{thm:global} we need more. We keep the separate bounds for the integrals of $g^{2a}g'$ and $g^{2a-2}(g')^2|\nabla u|^p$.

When $p\ge2$, H\"older's inequality combines these bounds into an $L^{p/(p-1)}$ estimate for the gradient of a power of $g(u)$. When $1<p<2$, the chain rule gives a source in $L^{1/(p-1)}$. Estimating its effect on the level sets gives the same limiting exponent. In either case, \eqref{eq:CRrange} yields $f(u)\in L^r$ for some $r>n$.

For $p\le n$ we apply the boundedness estimates to $F(u)$, using $-\Delta_p F(u)\le\lambda f(u)^p$. For $p>n$, the exponent $r/p$ need not exceed one. We instead estimate the measure of high superlevel sets by Morrey's inequality and use the divergence of $F$ at one. Section~\ref{sec:prelim} gives both arguments. Sections~\ref{sec:proof1} and~\ref{sec:proof2} establish the two weighted estimates locally and globally.

In Theorem~\ref{thm:weighted} we first estimate the reaction. We then use $f(t)\ge (1-t)^{-\mu}$ near one for $0<\mu<m$. With this lower bound, it suffices to have $r>n(\mu+p-1)/(\mu p)$ in the separation argument. If the weight tends to zero near the boundary, a weighted integral need not control the corresponding unweighted integral. This is where the distinction between the two cases in part (ii) enters.

For Theorem~\ref{thm:radial}, the starting point is the radial energy identity. Writing $w=-v'$ and taking $\lambda=1$, we have for $0<\rho<1$
\[
 F(v(\rho))=\frac{p-1}{p}\big(w(1)^p-w(\rho)^p\big)
 +(n-1)\int_\rho^1 w(r)^p\frac{\dd r}{r}.
\]
Thus it suffices to control the integral uniformly in $\rho$. We differentiate the radial equation and test stability with $v'\eta$. The terms containing $f'$ cancel. The choice $\eta=r^{-(n-2)/2}$, with suitable cutoffs, produces exactly the weight $1/r$ and the coefficient
\[
 n-1-\frac{p-1}{4}(n-2)^2.
\]
When this coefficient is positive, the integral is bounded by a multiple of $w(1)^p$. In Section~\ref{sec:proof3} we justify the test separately for each radial class. In Section~\ref{sec:proof4} we apply the estimate along the regular branch and then pass to the limit. We need no stability assumption on the extremal solution itself.

\section{Stability tests, boundedness and the reaction estimates}\label{sec:prelim}
\subsection{Composition tests and the weak chain rule}

The equation and the stability inequality contain the same gradient integral if we choose the tests appropriately. In the Dirichlet problem this gives an estimate in which $\lambda$ cancels.
\nopagebreak[4]
\begin{lemma}[Boundary-vanishing composition]\label{lem:master}
Let $h\in C^1([0,1))$. If $h(0)=0$ and $H(t)=\int_0^t h'(\tau)^2\dd\tau$, a regular stable global solution satisfies
\begin{equation}\label{eq:master}
\int_\Om\bigl[f'(u)h(u)^2-(p-1)f(u)H(u)\bigr]\leq0.
\end{equation}
\end{lemma}
\begin{proof}
Fix one solution and put $m=\max_{\overline\Om}u<1$. On $[0,m]$ both $h$ and $H$ have bounded derivatives. Their compositions therefore belong to $W^{1,p}$ and their traces are $h(0)=H(0)=0$. For $p<2$ the admissibility of $h(u)$ is part of Definition~\ref{def:stable}. Where $\nabla u\ne0$ its weighted energy density is $h'(u)^2|\nabla u|^p$, which extends by zero to the critical set. No uniform bound on $h'$ up to the singular level is needed.

\begin{align*}
\nabla H(u)&=H'(u)\nabla u=h'(u)^2\nabla u,\\
\int |\nabla u|^{p-2}\nabla u\cdot\nabla H(u)
&=\int h'(u)^2|\nabla u|^p=\lambda\int f(u)H(u),\\
\lambda\int f'(u)h(u)^2
&\leq(p-1)\int h'(u)^2|\nabla u|^p
=(p-1)\lambda\int f(u)H(u).
\end{align*}
The cancellation of $\lambda$ is the reason the resulting integral estimate has no dependence on a positive lower bound for that parameter.
\end{proof}

To use the bound for $f(u)$, we compute the equation satisfied by $F(u)$. When $f$ is nondecreasing, the gradient term has the right sign to give an upper bound by $\lambda f(u)^p$.
\nopagebreak[4]
\begin{lemma}\label{lem:chain}
For $\Phi\in C^2([0,1))$, if $\Phi'>0$, then
\begin{equation}\label{eq:chain}
-\Delta_p\Phi(u)=\lambda\Phi'(u)^{p-1}f(u)-(p-1)\Phi'(u)^{p-2}\Phi''(u)|\nabla u|^p.
\end{equation}
For nonnegative nondecreasing $f$, in particular
\begin{equation}\label{eq:Fsub}
-\Delta_pF(u)\leq\lambda f(u)^p.
\end{equation}
\end{lemma}
\begin{proof}
Write $T(z)=|z|^{p-2}z$ and take $\psi\ge0$ smooth with compact support. Testing with $\Phi'(u)^{p-1}\psi$ is legitimate since $\Phi'$ has a positive minimum on the range in question. The product rule yields
\begin{align*}
\lambda\int f(u)\Phi'(u)^{p-1}\psi
&=\int \Phi'(u)^{p-1}T(\nabla u)\cdot\nabla\psi\\
&\quad +(p-1)\int\Phi'(u)^{p-2}\Phi''(u)|\nabla u|^p\psi .
\end{align*}
In particular no second derivative of $u$ at a critical point is required.
The chain rule gives $|\nabla\Phi(u)|^{p-2}\nabla\Phi(u)=\Phi'(u)^{p-1}|\nabla u|^{p-2}\nabla u$. Its negative divergence is
\[
-\Phi'^{p-1}\Delta_pu-(p-1)\Phi'^{p-2}\Phi''|\nabla u|^p,
\]
which is \eqref{eq:chain}. Set $\Phi'=f$ and $\Phi''=f'\geq0$. If $f$ vanishes, first use $\Phi_\eps=F+\eps u$ to obtain a positive derivative, and then let $\eps\downarrow0$ after discarding the nonpositive term. Indeed the flux is $(f(u)+\eps)^{p-1}T(\nabla u)$, dominated for $0<\eps<1$ by $(1+\sup f(u))^{p-1}|\nabla u|^{p-1}$ on the support of $\psi$. The right source converges from $\lambda(f+\eps)^{p-1}f$ to $\lambda f^p$, proving \eqref{eq:Fsub} also in that case.
\end{proof}

\subsection{Elementary absorption and separation lemmas}

When a derivative falls on the cutoff, we have to absorb part of the resulting product into the gradient integral. We record the dependence on the absorption parameter and a simple bound for the integral that remains.
\nopagebreak[4]
\begin{lemma}\label{lem:young}
For $q>1$, $X,Y\geq0$, and $\delta>0$,
\begin{equation}\label{eq:youngexplicit}
XY\leq\delta X^q+(q-1)q^{-q/(q-1)}\delta^{-1/(q-1)}Y^{q/(q-1)}.
\end{equation}
If $0<\theta<1$ and $J\leq A+BJ^\theta$ with $A,B\geq0$, then
\begin{equation}\label{eq:sublinearbound}
J\leq\max\{2A,(2B)^{1/(1-\theta)}\}.
\end{equation}
\end{lemma}
\begin{proof}
For later use, the equivalent product estimate for $U,V\ge0$ is obtained by putting $X=U^{1/q}$ and $Y=V^{1-1/q}$ in \eqref{eq:youngexplicit}. The powers become $X^q=U$ and $Y^{q/(q-1)}=V$, so a prescribed fraction of $U$ can be absorbed at the cost of a multiple of $V$.
Fix $Y$ and maximize $\varphi(X)=XY-\delta X^q$ for $X\geq0$. If $Y=0$ the inequality is immediate. Otherwise $\varphi'(X)=Y-q\delta X^{q-1}$ vanishes at
\[
X_0=\left(\frac{Y}{q\delta}\right)^{1/(q-1)}.
\]
Since $\varphi''(X)=-q(q-1)\delta X^{q-2}<0$ for $X>0$, this is the maximum. Substitution gives
\begin{align*}
\varphi(X_0)&=Y^{q/(q-1)}\delta^{-1/(q-1)}
\left(q^{-1/(q-1)}-q^{-q/(q-1)}\right)\\
&=(q-1)q^{-q/(q-1)}\delta^{-1/(q-1)}Y^{q/(q-1)},
\end{align*}
which proves \eqref{eq:youngexplicit}. For \eqref{eq:sublinearbound}, either $J\leq2A$, or $J-A>J/2$, so $J/2\leq BJ^\theta$. Dividing by $J^\theta>0$ yields $J^{1-\theta}\leq2B$. If $B=0$, the second alternative cannot occur.
\end{proof}

In both the local and radial arguments we obtain a bound on $F(u)$. The following observation explains why this suffices even if $f$ vanishes on an interval.
\nopagebreak[4]
\begin{lemma}[A bounded primitive excludes contact]\label{lem:separation}
Let $f\geq0$ be continuous on $[0,1)$, with $F(1)=\infty$. For each $M<\infty$ there exists $b_M<1$ such that $F(z)\leq M$, $0\leq z<1$, implies $z<b_M$. The conclusion holds almost everywhere for measurable functions and passes to pointwise limits bounded by the same $b_M$.
\end{lemma}
\begin{proof}
If $\|F(u_j)\|_\infty\le M$ for a sequence, set $N_j=\{F(u_j)>M\}$. Then $|\bigcup_jN_j|\le\sum_j|N_j|=0$. This gives a single exceptional set for the limiting argument. For a continuous representative, a violation at an interior point would hold on an open ball, which has positive measure.
Choose $b_M<1$ with $F(b_M)>M$, possible by divergence. If $z\geq b_M$, then
\[
F(z)-F(b_M)=\int_{b_M}^z f(t)\dd t\geq0,
\]
contradicting $F(z)\leq M$. Apply this outside the null set of failure of a measurable bound. For a sequence $z_j\leq b_M$ with $z_j\to z$, taking limits gives $z\leq b_M<1$. No strict monotonicity of $F$ is needed.
\end{proof}

\subsection{Global and local boundedness of subsolutions}

How much integrability of the source do we need to bound a subsolution? We first consider zero boundary values, so that we can test with any positive truncation. In Theorem~\ref{thm:global} we take $V=F(u)$ and $G=\lambda f(u)^p$.
\nopagebreak[4]
\begin{lemma}[Global bound]\label{lem:globalbound}
If $V\geq0$, $V\in W^{1,p}_0(\Om)$, $-\Delta_pV\leq G$, $G\geq0$, and $G\in L^m$ with $m>\max\{1,n/p\}$, then $\|V\|_\infty\leq C\|G\|_m^{1/(p-1)}$.
\end{lemma}
\begin{proof}
If $\|G\|_m=0$, testing with $V$ gives $\int|\nabla V|^p=0$ and the zero trace gives $V=0$. Otherwise take $k\ge0$, $A_k=\{V>k\}$ and $Z=(V-k)_+$. The truncation satisfies $\nabla Z=\mathbf1_{A_k}\nabla V$ almost everywhere. In particular
\[
\int T(\nabla V)\cdot\nabla Z=\int_{A_k}|\nabla V|^p=\int|\nabla Z|^p,
\qquad T(z)=|z|^{p-2}z .
\]
In the source integral the three factors are $G,Z,\mathbf1_{A_k}$, with reciprocal exponents $1/m,1/P,1-1/m-1/P$.
Choose $P>p$ such that $W^{1,p}_0\hookrightarrow L^P$ and $P(1-1/m)>p$. If $p<n$, choose $P=np/(n-p)$; the inequality is equivalent to $m>n/p$. If $p\geq n$, choose a sufficiently large finite $P$. With $A_k=\{V>k\}$ and $Z=(V-k)_+$, testing and applying Sobolev and H\"older give
\[
\|Z\|_P^p\leq C\int|\nabla Z|^p\leq C\int_{A_k}GZ
\leq C\|G\|_m\|Z\|_P|A_k|^{1-1/m-1/P}.
\]
Divide by $\|Z\|_P$ when it is nonzero. For $h>k$, $Z\geq h-k$ on $A_h$, hence
\[
|A_h|\leq C\|G\|_m^{P/(p-1)}(h-k)^{-P}|A_k|^\beta,
\quad\beta=\frac{P(1-1/m)-1}{p-1}>1.
\]
For an explicit iteration, set $k_j=D(1-2^{-j})$, $Y_j=|A_{k_j}|$, $A=C\|G\|_m^{P/(p-1)}$. Then
\[
Y_{j+1}\leq AD^{-P}2^{P(j+1)}Y_j^\beta.
\]
Choose $D$ so that $AD^{-P}2^P|\Om|^{\beta-1}\leq2^{-P/(\beta-1)}$. Induction gives $Y_j\leq|\Om|2^{-Pj/(\beta-1)}$: substituting this bound in the right side produces the next power of two. Therefore $|\{V>D\}|=0$, and $D=C\|G\|_m^{1/(p-1)}$ has the required size.
One possible choice is
\[
D=A^{1/P}2^{1+1/(\beta-1)}|\Om|^{(\beta-1)/P}.
\]
With this choice the smallness condition holds with equality. If the bound holds at step $j$, then
\begin{align*}
Y_{j+1}
&\leq AD^{-P}2^{P(j+1)}|\Om|^\beta
2^{-Pj\beta/(\beta-1)}\\
&=|\Om|\left(AD^{-P}2^P|\Om|^{\beta-1}\right)
2^{-Pj/(\beta-1)}\\
&\leq|\Om|2^{-P(j+1)/(\beta-1)}.
\end{align*}
The initial value satisfies $Y_0=|\{V>0\}|\leq|\Om|$. Since $\{V>D\}\subset\{V>k_j\}$ for every $j$, its measure is bounded by $\lim_jY_j=0$.
\end{proof}

Without boundary data, a bound on $G$ alone cannot control $V$. For example, any positive constant solves the equation with $G=0$. For Theorem~\ref{thm:interior} it suffices to include the $L^p$ norm of $V$ on the larger ball.
\nopagebreak[4]
\begin{lemma}[Local bound]\label{lem:localbound}
For a nonnegative subsolution $-\Delta_pV\leq G$ in $B_R$, where $G\geq0$ and $m>\max\{1,n/p\}$,
\begin{equation}\label{eq:localbound}
\|V\|_{\infty,B_r}\leq C\left(\|V\|_{p,B_R}+\|G\|_{m,B_R}^{1/(p-1)}\right),\qquad0<r<R.
\end{equation}
The constant depends on $n,p,m,r,R$.
\end{lemma}
\begin{proof}
We first perform the computation for bounded $V$ and then justify it for arbitrary $V\in W^{1,p}_{\rm loc}(B_R)\cap L^p(B_R)$. We take $m$ finite, reducing an $L^\infty$ bound to a finite exponent on the ball if necessary.
Let $K=\|G\|_m^{1/(p-1)}+\eps$, $W=V+K$, $b=G/W^{p-1}$. Then $\|b\|_m\leq1$ and $-\Delta_pW\leq bW^{p-1}$. For $k\geq p$, test with $\eta^pW^{k-p+1}$. Its gradient is
\[
p\eta^{p-1}W^{k-p+1}\nabla\eta+(k-p+1)\eta^pW^{k-p}\nabla W.
\]
Consequently
\begin{align*}
(k-p+1)\int\eta^pW^{k-p}|\nabla W|^p
&\leq\int b\eta^pW^k\\
&\quad+p\int\eta^{p-1}W^{k-p+1}|\nabla W|^{p-1}|\nabla\eta|.
\end{align*}
Young's inequality absorbs half the gradient term. Since $k-p+1\geq1$, the result implies
\[
\int\eta^pW^{k-p}|\nabla W|^p
\leq C_p\left(\int b\eta^pW^k+\int W^k|\nabla\eta|^p\right).
\]
For the cross term, write $\beta=k-p+1$ and set
\[
\mathcal A=\eta^pW^{k-p}|\nabla W|^p,\qquad
\mathcal B=W^k|\nabla\eta|^p.
\]
The cross-term density without its factor $p$ equals $\mathcal A^{(p-1)/p}\mathcal B^{1/p}$, since its exponent of $W$ is
\[
\frac{(k-p)(p-1)+k}{p}=k-p+1.
\]
Lemma~\ref{lem:young}, with exponent $p/(p-1)$ and a coefficient chosen to produce $\beta\mathcal A/2$, yields
\[
p\mathcal A^{(p-1)/p}\mathcal B^{1/p}
\leq\frac\beta2\mathcal A+C_p\beta^{1-p}\mathcal B.
\]
After integration, move $\beta\int\mathcal A/2$ to the left and divide by $\beta/2$. The coefficients are $2/\beta$ and $C_p\beta^{-p}$, both bounded for $\beta\geq1$, giving the displayed estimate.
Set $Z=\eta W^{k/p}$ and use
\[
\nabla Z=W^{k/p}\nabla\eta+\frac{k}{p}\eta W^{k/p-1}\nabla W.
\]
Sobolev's inequality and $|X+Y|^p\leq2^{p-1}(|X|^p+|Y|^p)$ yield
\begin{equation}\label{eq:moser}
\|Z\|_P^p\leq Ck^p\left(\int W^k|\nabla\eta|^p+\int bZ^p\right).
\end{equation}
Here choose $P>pm'>p$, $m'=m/(m-1)$, possible because $m>n/p$ (and with arbitrarily large finite $P$ if $p\geq n$). Choose $0<\theta<1$ with
\[
\frac1{pm'}=\frac\theta P+\frac{1-\theta}{p}.
\]
Solving this relation gives $\theta=P/[m(P-p)]$. The strict inequality $P>pm'$ is equivalent to $m(P-p)>P$, so $0<\theta<1$ as required.
Then
\begin{align*}
\int bZ^p&\leq\|Z\|_{pm'}^p\leq\|Z\|_P^{p\theta}\|Z\|_p^{p(1-\theta)}\\
&\leq\delta\|Z\|_P^p+C_\theta\delta^{-\theta/(1-\theta)}\|Z\|_p^p.
\end{align*}
Choose $\delta=(2Ck^p)^{-1}$ in \eqref{eq:moser} and absorb. For $B_\rho\subset B_\sigma$, choose $\eta=1$ on $B_\rho$, supported in $B_\sigma$, with $|\nabla\eta|\leq C/(\sigma-\rho)$. With $\chi=P/p>1$ and a fixed exponent $a_0>0$ one obtains
\[
\|W\|_{k\chi,B_\rho}\leq\left[Ck^{a_0}\bigl(1+(\sigma-\rho)^{-p}\bigr)\right]^{1/k}\|W\|_{k,B_\sigma}.
\]
Take $k_j=p\chi^j$, $\rho_j=r+(R-r)2^{-j}$, and iterate from $B_{\rho_j}$ to $B_{\rho_{j+1}}$. The logarithm of the product of constants is bounded by
\[
\sum_{j=0}^\infty\frac{C+Cj+a_0\log k_j}{k_j}<\infty.
\]
Indeed, $k_j=p\chi^j$ and $\log k_j=\log p+j\log\chi$, so
\[
\sum_{j\geq0}\frac1{k_j}=\frac1p\frac\chi{\chi-1},\qquad
\sum_{j\geq0}\frac j{k_j}=\frac1p\frac\chi{(\chi-1)^2}.
\]
Also $\rho_j-\rho_{j+1}=(R-r)2^{-j-1}$, so the logarithm of its inverse contributes at most a constant times $j+1$. These two convergent series therefore bound every factor in the iteration product.
Thus $\|W\|_{\infty,B_r}\leq C\|W\|_{p,B_R}$. Since $W=V+K$ and $\|K\|_{p,B_R}=K|B_R|^{1/p}$, letting $\eps\downarrow0$ proves \eqref{eq:localbound}. 

To justify the power test, fix a step with $W\in L^k(B_\sigma)$ and let $W_L=\min(W,L)$, $L>K$. Use $\eta^p W W_L^{k-p}$ and set $Z_L=\eta W W_L^{(k-p)/p}$. For fixed $L$ the scalar test is Lipschitz on the range of $W$. Off the level $W=L$,
\[
\nabla(W W_L^{k-p})=W_L^{k-p}
(1+(k-p)\mathbf1_{\{W<L\}})\nabla W.
\]
The coefficient in parentheses is at least one. The cross term is bounded by Young's inequality with
\[
\mathcal A_L=\eta^p W_L^{k-p}|\nabla W|^p,\qquad
\mathcal B_L=W^p W_L^{k-p}|\nabla\eta|^p .
\]
The source equals $\int b Z_L^p$, and
$|\nabla(W W_L^{(k-p)/p})|\le(k/p)W_L^{(k-p)/p}|\nabla W|$.
Consequently \eqref{eq:moser} holds with $Z_L$ and $\mathcal B_L$ in place of $Z$ and $W^k|\nabla\eta|^p$. After interpolation and absorption, $Z_L^p\le\eta^p W^k$ and $\mathcal B_L\le W^k|\nabla\eta|^p$ bound the right side independently of $L$. Monotone convergence on the left gives the next exponent. The induction starts at $k=p$.
\end{proof}

\subsection{Scalar CR coercivity}
For the next two lemmas assume $f\ge0$ is nondecreasing, $C^1$ on $[0,1)$ and $C^2$ near one, with $f(t)\to\infty$ and $f'>0$ near one. Write $\underline\gamma=\liminf_{t\uparrow1}ff''/(f')^2>0$. The scalar estimates need neither $\underline\gamma>1$ nor divergence of the primitive. To allow a flat initial part set
\begin{equation}\label{eq:g}
g(t)=f(t)+t+1.
\end{equation}

Adding $t+1$ ensures that $g$ and $g'$ are positive, even where $f$ is constant. We check that $g$ retains the growth of $f$ near one and derive the lower bound for $g'$ used in Section~\ref{sec:proof1}.
\nopagebreak[4]
\begin{lemma}[Preservation of the CR tail]\label{lem:gtail}
For $g$ defined in \eqref{eq:g}, $g\geq1$, $g'\geq1$, and $f\leq g$. For every $0<\gamma_0<\underline\gamma$, inequalities \eqref{eq:gtail} and \eqref{eq:growth} hold, with a positive constant in the second inequality valid throughout $[0,1)$.
\end{lemma}
\begin{proof}
On a final interval $f>0$ and $f'>0$, so the following quotients are well defined.
Direct differentiation gives $g'=f'+1$ and $g''=f''$. Fix $0<\gamma_0<\underline\gamma$ and choose $\gamma_0<\gamma_1<\underline\gamma$. The strict positive lower bound on the quotient implies $f'\to\infty$: integrate
\[
\left(f'/f^{\gamma_1}\right)'=\frac{ff''-\gamma_1(f')^2}{f^{\gamma_1+1}}\geq0
\]
near $1$, obtaining $f'\geq cf^{\gamma_1}\to\infty$. More precisely, integrating between $t_0$ and $t$ on that tail gives
\[
\frac{f'(t)}{f(t)^{\gamma_1}}\geq\frac{f'(t_0)}{f(t_0)^{\gamma_1}}>0.
\]
Because $f\to\infty$ and $t+1$ is bounded, $g/f=1+(t+1)/f\to1$. Similarly $g'/f'=1+1/f'\to1$. Consequently
\[
\frac{gg''}{(g')^2}
=\frac{ff''}{(f')^2}\frac gf\left(\frac{f'}{f'+1}\right)^2.
\]
The second and third factors tend to one. Since $\gamma_1>\gamma_0$ and the first factor is at least $\gamma_1$ sufficiently near $1$, their product is at least $\gamma_0$ on a smaller tail. Therefore
\begin{equation}\label{eq:gtail}
gg''\geq\gamma_0(g')^2\quad\text{sufficiently near }1.
\end{equation}
On this smaller tail,
\[
\left(\frac{g'}{g^{\gamma_0}}\right)'
=\frac{gg''-\gamma_0(g')^2}{g^{\gamma_0+1}}\geq0.
\]
Fixing a point $t_1$ there and integrating gives $g'(t)/g(t)^{\gamma_0}\geq g'(t_1)/g(t_1)^{\gamma_0}$. On $[0,t_1]$, the continuous ratio $g'/g^{\gamma_0}$ has a positive minimum because $g'\geq1$. Taking the smaller of these two positive constants proves
\begin{equation}\label{eq:growth}
g'\geq c g^{\gamma_0}\quad(0\leq t<1).
\end{equation}
\end{proof}
Choose $a>0$ satisfying
\begin{equation}\label{eq:a}
(p-1)a^2<2a-1+\gamma_0,
\end{equation}
and set $L=2a-1+\gamma_0>0$, $A=a^2/L$, $r_a=2a+\gamma_0$. For either $h=g^a$ or $h=g^a-g(0)^a$, $h'=ag^{a-1}g'$ and $H(t)=\int_0^t h'^2$ is the same.

In the Dirichlet problem we subtract $g(0)^a$ to make the test vanish on the boundary. In the interior the cutoff already serves this purpose. We treat both choices together and keep track of $A$, since the local argument requires $b$ slightly larger than $p-1$.
\nopagebreak[4]
\begin{lemma}[Scalar estimates]\label{lem:coercivity}
One has
\begin{equation}\label{eq:H}
H\leq A g^{2a-1}g'+C_0,\qquad H\leq C_1g^{2a-1}g'.
\end{equation}
For every fixed $b>0$ with $bA<1$, and either choice of $h$, there are constants $c,C>0$ such that
\begin{equation}\label{eq:coercivity}
f'h^2-bfH\geq c g^{r_a}-C.
\end{equation}
For $p\geq2$ and $h=g^a$, also
\begin{equation}\label{eq:weights}
\frac{h^p}{h'^{p-2}}+\frac{H^p}{h'^{2(p-1)}}\leq Cg^{e_a},
\qquad e_a=2a+(p-2)(1-\gamma_0).
\end{equation}
\end{lemma}
\begin{proof}
A bound of the form $H\le C_1g^{2a-1}g'$ alone would not suffice, since $bC_1$ might exceed one. To obtain the sharper coefficient, we use $h'=ag^{a-1}g'$ for both choices of $h$.
On the tail \eqref{eq:gtail},
\begin{align*}
\left(g^{2a-1}g'\right)'
&=(2a-1)g^{2a-2}(g')^2+g^{2a-1}g''\\
&\geq L g^{2a-2}(g')^2.
\end{align*}
Since $H'=a^2g^{2a-2}(g')^2$, integration proves the first bound in \eqref{eq:H}. The product $g^{2a-1}g'$ is bounded below by a positive number on a compact interval, and by \eqref{eq:growth} tends to infinity on the tail because $2a-1+\gamma_0>0$. This absorbs $C_0$ and proves the second bound.
More precisely, fix $t_0$ in the interval where \eqref{eq:gtail} holds. For $t\geq t_0$,
\begin{align*}
H(t)&=H(t_0)+a^2\int_{t_0}^t g^{2a-2}(g')^2\dd\tau\\
&\leq H(t_0)+\frac{a^2}{L}
\left[g(t)^{2a-1}g'(t)-g(t_0)^{2a-1}g'(t_0)\right].
\end{align*}
Increasing a constant to cover $[0,t_0]$ yields $H\leq Ag^{2a-1}g'+C_0$ everywhere. The product $P(t)=g(t)^{2a-1}g'(t)$ satisfies $P(t)\geq c g(t)^L\to\infty$ on the tail. Thus $m_0:=\inf_{[0,1)}P(t)>0$, and
\[
Ag^{2a-1}g'+C_0\leq\left(A+\frac{C_0}{m_0}\right)g^{2a-1}g'.
\]
This proves the second inequality with a fixed constant independent of the solution.

If $h=g^a-c$ with $c=g(0)^a$, put $X=g^a$ and use $2cX\leq\eps X^2+c^2/\eps$ to obtain
\[
(X-c)^2=X^2-2cX+c^2\geq(1-\eps)X^2-c^2/\eps.
\]
Since $X\geq c$, also $0\leq(X-c)^2\leq X^2$. If $h=g^a$, the bounds hold with $c=0$. Consequently
\begin{align*}
f'h^2&=(g'-1)h^2=g'h^2-h^2\\
&\geq(1-\eps)g^{2a}g'-C_\eps g'-Cg^{2a},\\
bfH&\leq bgH\leq bA g^{2a}g'+bC_0g.
\end{align*}
Subtracting these estimates gives
\[
f'h^2-bfH\geq(1-\eps-bA)g^{2a}g'-C_\eps g'-Cg^{2a}-Cg.
\]
Choose $\eps$ with $\kappa=1-\eps-bA>0$. The ratios of the last three terms to $g^{2a}g'$ are bounded by $C_\eps g^{-2a}$, $C/g'$, and $Cg^{1-2a-\gamma_0}$, respectively. They tend to zero. Absorb them on the tail and bound them on the remaining compact interval to obtain
\[
f'h^2-bfH\geq\frac\kappa2 g^{2a}g'-C\geq c g^{2a+\gamma_0}-C,
\]
which is \eqref{eq:coercivity}.

For $h=g^a$, explicit exponent arithmetic gives
\[
\frac{h^p}{h'^{p-2}}=a^{2-p}g^{ap-(a-1)(p-2)}g'^{2-p}
=Cg^{2a+p-2}g'^{2-p}.
\]
Likewise, by \eqref{eq:H},
\begin{align*}
\frac{H^p}{h'^{2(p-1)}}
&\leq Cg^{p(2a-1)-2(p-1)(a-1)}g'^{p-2(p-1)}\\
&=Cg^{2a+p-2}g'^{2-p}.
\end{align*}
When $p\geq2$, \eqref{eq:growth} implies $g'^{2-p}\leq Cg^{\gamma_0(2-p)}$. Adding exponents gives $2a+p-2+\gamma_0(2-p)=e_a$, proving \eqref{eq:weights}. This sign restriction is essential to the interior argument.
\end{proof}

For the CR estimates, let $\underline\gamma>1$. Increasing $a$ improves the integrability exponent, but the coefficient in \eqref{eq:H} must stay below $1/(p-1)$. The next lemma gives the range of $a$ for which both requirements hold.
\nopagebreak[4]
\begin{lemma}[Choosing the strict CR exponents]\label{lem:exponents}
If $s<\mathcal R_p(\underline\gamma)$, one can choose $r>s$, $1<\gamma_0<\underline\gamma$, and $a>0$ such that
\[
r<2a+\gamma_0,\qquad (p-1)a^2<2a-1+\gamma_0.
\]
The additional gradient estimate below will enlarge the resulting range.
\end{lemma}
\begin{proof}
For $a>0$ the two requirements are a lower bound on $a$ from integrability and an upper bound from absorption. More precisely,
\[
2a+\gamma_0>r\iff a>(r-\gamma_0)/2,\qquad
(p-1)A<1\iff (p-1)a^2-2a+1-\gamma_0<0.
\]
First choose $s<r<\mathcal R_p(\underline\gamma)$. The function $\gamma\mapsto\mathcal R_p(\gamma)$ is continuous and strictly increasing for $\gamma>1$, since
\[
\mathcal R_p'(\gamma)
=1+\frac{1}{\sqrt{1+(p-1)(\gamma-1)}}>0.
\]
Choose $1<\gamma_0<\underline\gamma$ with $\mathcal R_p(\gamma_0)>r$. The two roots of
\[
P(a)=(p-1)a^2-2a+1-\gamma_0
\]
are
\[
a_\pm=\frac{1\pm\sqrt{1+(p-1)(\gamma_0-1)}}{p-1}.
\]
Since $\gamma_0>1$, $a_-<0<a_+$. Factorization gives $P(a)=(p-1)(a-a_-)(a-a_+)<0$ whenever $0<a<a_+$. Furthermore $\gamma_0+2a_+=\mathcal R_p(\gamma_0)>r$. Thus
\[
\ell:=\max\left\{0,\frac{r-\gamma_0}{2}\right\}<a_+.
\]
Take $a=(\ell+a_+)/2$. It lies strictly between zero and $a_+$, and $a>(r-\gamma_0)/2$. These are exactly the two desired inequalities. The identity $P(a)<0$ also implies $2a-1+\gamma_0>(p-1)a^2>0$, so the denominator in the scalar estimates is positive.
\end{proof}

\subsection{From weighted energy to higher integrability}

The proof of Lemma~\ref{lem:coercivity} gives, before the last use of \eqref{eq:growth},
\begin{equation}\label{eq:retained}
 f'h^2-bfH\ge c g^{2a}g'-C,\qquad
 0\le fH\le C g^{2a}g'.
\end{equation}
The second inequality follows from \eqref{eq:H} and $f\le g$. The first retains the full derivative of $g$ even when it grows much faster than $g^{\gamma_0}$. This distinction is important for $p>2$.
We will use the same exponent for two different estimates. For $k>2/(p-1)$ set $p'=p/(p-1)$ and define
\begin{equation}\label{eq:Qk}
 Q_p(k,n)=
 \begin{cases}
 \displaystyle\frac{n((p-1)k+p-2)}{n(p-1)-p},& n>p',\\
 +\infty,& n\le p'.
 \end{cases}
\end{equation}
When $n>p'$, multiplying by the positive denominator gives
\[
 Q_p(k,n)>n\quad\Longleftrightarrow\quad n<k+2.
\]
When $n\le p'$ the right inequality holds automatically since $k>2/(p-1)$. The symbol $+\infty$ below allows all finite exponents, without asserting an endpoint estimate.

For $p\ge2$ we can combine the two integrals below without imposing any upper bound on the growth of $g'$.
\begin{lemma}[Two weighted integrals and a Sobolev estimate]\label{lem:gain}
Let $U$ be a ball or a bounded smooth domain, $p\ge2$, $k=2a>2/(p-1)$. Suppose $g\ge1$ and $g'\ge c g^\sigma$ for some $\sigma>(p-2)/(p-1)$. If a family of regular functions $u$ with $0\le u<1$ satisfies
\begin{equation}\label{eq:pair}
 \int_U (X+Y)\dd x\le C,\quad
 X=g^{k-2}(g')^2|\nabla u|^p,\qquad Y=g^kg',
\end{equation}
then $\|g(u)\|_{L^r(U)}\le C_r$ for every $1\le r<Q_p(k,n)$. Scalar factors in the integrals are evaluated at $u$.
\end{lemma}
\begin{proof}
Put $s=p'$ and $\beta=1+(k-2/(p-1))/s=((p-1)k+p-2)/p$. Then
\begin{align*}
 X^{1/(p-1)}Y^{(p-2)/(p-1)}
 &=g^{(k-2+k(p-2))/(p-1)}(g')^{p/(p-1)}|\nabla u|^{p/(p-1)}\\
 &=g^{s(\beta-1)}(g')^s|\nabla u|^s
 =\beta^{-s}|\nabla(g(u)^\beta)|^s .
\end{align*}
For $p>2$ H\"older's inequality bounds its integral by
$(\int_U X)^{1/(p-1)}(\int_U Y)^{(p-2)/(p-1)}$. For $p=2$ the product is $X$. Furthermore
\[
 \beta s=k+(p-2)/(p-1)<k+\sigma,\qquad
 g^{\beta s}\le g^{k+\sigma}\le c^{-1}Y .
\]
Thus $g(u)^\beta$ is uniformly bounded in $W^{1,s}(U)$. For $s<n$ the resulting exponent of $g(u)$ is
$\beta ns/(n-s)=Q_p(k,n)$. For $s=n$ take any finite embedding exponent larger than $r/\beta$. If $s>n$, use the embedding into bounded functions.
\end{proof}

\subsection{A convex composition for zero boundary data}
If $p<2$, the preceding calculation would involve a negative power of $Y$. We use a convex function of $u$ instead, as in \cite[(3.33)--(3.36)]{CES}, and estimate its level sets. Here $h$ is a spatial weight. We will apply the lemma with $z=f$ and with $z=g=f+t+1$.

\begin{lemma}[Convex composition estimate]\label{lem:weightedGain}
Let $1<p\le2$, $n\ge2$, and let $u$ solve \eqref{eq:weightedP} with zero trace, $0<\lambda\le\lambda_1$, and $0\le h\in L^\infty$. Let $z$ be positive, nondecreasing, $C^1$ on $[0,1)$, $C^2$ and convex near one, with $0\le f\le z$. Suppose, for a fixed $k>2/(p-1)$, that
\[
 \int_\Omega h z(u)^k z'(u)\dd x\le C .
\]
Then $\|z(u)\|_{L^r(\Omega)}\le C_r$ for every $1\le r<Q_p(k,n)$.
\end{lemma}
\begin{proof}
Set $b=1/(p-1)\ge1$ and $\ell=k+1-b>1$. On the convex tail choose a smooth nondecreasing cutoff $\chi$ equal to zero before that tail and one near the endpoint. Put
\[
 \Phi(t)=\int_0^t\chi(s)\ell z(s)^{\ell-1}z'(s)\dd s .
\]
The derivative is nonnegative and nondecreasing, since each factor is nonnegative and nondecreasing on the support of $\chi$. Thus $\Phi$ is convex and equals $z^\ell$ plus a constant near one. Lemma~\ref{lem:chain}, applied first to $\Phi+\varepsilon t$ with the bounded weight retained in the source, gives
\[
 -\Delta_p V\le G:=\lambda h f(u)\Phi'(u)^{p-1},
 \qquad V=\Phi(u)\in W^{1,p}_0(\Omega).
\]
For each fixed regular solution the flux converges by dominated convergence after the term of favorable sign is discarded. Since $(p-1)b=1$,
\[
 G^b\le C\|h\|_\infty^{b-1} h z^b z^{\ell-1}z'
 \le C h z^k z'.
\]
For $b=1$ omit the factor $\|h\|_\infty^{b-1}$. Thus $\|G\|_b\le C$.
For $A_t=\{V>t\}$ test with $Z=\min\{(V-t)_+,t\}$, $t\ge1$. For any finite Sobolev exponent $P>p$ allowed by $W^{1,p}_0\hookrightarrow L^P$,
\[
 t^p|A_{2t}|^{p/P}\le \|Z\|_P^p
 \le C\int|\nabla Z|^p\le Ct\int_{A_t} G
 \le Ct |A_t|^{1-1/b}.
\]
For $b=1$ the last factor is replaced by one. Beginning with $|A_t|\le|\Omega|$, induction gives $|A_t|\le C_j t^{-d_j}$ for $t\ge1$, with
\[
 d_0=0,\qquad d_{j+1}=\frac Pp\left(p-1+(1-1/b)d_j\right).
\]
Indeed, use the preceding inequality at $t/2$ for $t\ge2$ and enlarge the constant below two. For $n>p$, set $P=np/(n-p)$. If $n>pb$, the ratio $n(1-1/b)/(n-p)$ is less than one and
$d_j\to nb(p-1)/(n-pb)$. For $p<n\le pb$ the ratio is at least one, so $d_j\to\infty$. When $n=p$, we can choose $P$ arbitrarily large already in the first step.
By $\int V^q=q\int_0^\infty t^{q-1}|A_t|\dd t$, every $q<d_j$ is available. Since $z^\ell\le C+V$, this yields any exponent below
\[
 \ell\frac{nb(p-1)}{n-pb}
 =\frac{n((p-1)k+p-2)}{n(p-1)-p}
\]
when $n>pb=p'$, and every finite exponent otherwise. This proves the assertion for each fixed $k$.
\end{proof}

\subsection{Excluding contact when the operator exponent exceeds the dimension}
When $p>n$, the exponent $r$ may lie between $n$ and $p$. We can still rule out contact by estimating the size of the set where $u$ is close to one.
\begin{lemma}[Superlevel estimate for $p>n$]\label{lem:highp}
Let $p>n$, $0<\lambda\le\lambda_1$, and assume $\|f(u)\|_{L^r(U)}\le C$ for some $r>n$. Suppose $f$ is nonnegative and nondecreasing and $F(1)=\infty$. Then regular solutions of $-\Delta_pu=\lambda f(u)$, $0\le u<1$, are uniformly separated from one on $B_{1/2}$ if $U=B_{3/4}$, or on all of $U$ for zero Dirichlet data on a smooth bounded domain.
\end{lemma}
\begin{proof}
Take a fixed cutoff $\eta\in C_c^\infty(B_{3/4})$, equal to one on $B_{1/2}$ and between zero and one, or take $\eta=1$ for zero boundary data. Let $t\in(0,1)$, $d=1-t$, $z=(u-t)_+$, $A=\{u>t\}\cap U$ and $m=|A|$. Testing with $\eta^p z$ and using Young's inequality gives
\begin{align*}
 \int \eta^p|\nabla z|^p
 &\le \lambda_1 d\int_A f(u)+p\int_A(\eta|\nabla z|)^{p-1}z|\nabla\eta|\\
 &\le C d m^{1-1/r}+\tfrac12\int\eta^p|\nabla z|^p+C d^p m .
\end{align*}
Thus $\int|\nabla(\eta z)|^p\le C d m^{1-1/r}$ since $d\le1$ and $m\le |U|$. Extend $Z=\eta z$ by zero. If $m>0$, every ball of volume $2m$ contains a point where $Z=0$. Comparing a maximum point with such a point in the ball centered there, Morrey's inequality yields
\[
 \|Z\|_\infty^p\le C m^{p/n-1}\int|\nabla Z|^p\le C d m^{p/n-1/r}.
\]
Suppose a sequence has supremum tending to one on the target set. For each fixed $t$ some member has $\|Z\|_\infty\ge d/2$. By monotonicity $m f(t)^r\le C$. For $t$ near one we obtain
\[
 d^{p-1}\le C m^{p/n-1/r}\le C f(t)^{1-pr/n},
 \qquad f(t)\le C(1-t)^{-\frac{n(p-1)}{pr-n}} .
\]
The constants are independent of $t$ and of the chosen member. Since $r>n$, the exponent is less than one. Integration contradicts $F(1)=\infty$.
\end{proof}
\subsection{Compactness after uniform separation}

Lemma~\ref{lem:separation} gives the same gap for the pointwise limit. To show that the limit solves the equation, we also need convergence of the flux. Once the solutions stay below a fixed $b<1$, the usual regularity estimates give this convergence.
\nopagebreak[4]
\begin{lemma}[Endpoint passage for a separated family]\label{lem:globalendpoint}
Let $\Om$ be bounded and smooth, $\lambda_j\to\lambda_*<\infty$, and let $u_j$ be regular solutions of \eqref{eq:model} with $0\leq u_j\leq b<1$. If $u_j$ converges pointwise to $u_*$, then $u_*\in W^{1,p}_0(\Om)$ solves the equation at $\lambda_*$ and has the usual bounded-reaction regularity.
\end{lemma}
\begin{proof}
As in our applications, assume that $f$ is continuous on $[0,1)$. In particular, it is bounded and uniformly continuous on $[0,b]$.
Let $M_f=\max_{0\leq t\leq b}|f(t)|$ and choose $L$ with $\lambda_j\leq L$. Testing by $u_j$ gives
\[
\int_\Om|\nabla u_j|^p
=\lambda_j\int_\Om f(u_j)u_j
\leq L M_f b|\Om|.
\]
Since $\|\lambda_j f(u_j)\|_\infty\leq LM_f$, the interior and boundary estimates in \cite{DiBenedetto,Tolksdorf,Lieberman} give a uniform bound in $C^{1,\alpha}(\overline\Om)$ for some $\alpha>0$. We use these estimates only after obtaining the uniform gap. By compactness a subsequence converges in $C^1(\overline\Om)$ to a function $v$. Pointwise convergence gives $v=u_*$, and uniform convergence preserves the zero boundary values.

The map $T(z)=|z|^{p-2}z$ is continuous for every $p>1$ and uniformly continuous on a bounded set. Uniform convergence of the gradients thus gives $T(\nabla u_j)\to T(\nabla u_*)$ uniformly. Also $f(u_j)\to f(u_*)$ pointwise and $|\lambda_j f(u_j)|\leq LM_f$. For a fixed smooth test $\psi$, dominated convergence yields
\begin{align*}
\int_\Om T(\nabla u_*)\cdot\nabla\psi
&=\lim_j\int_\Om T(\nabla u_j)\cdot\nabla\psi\\
&=\lim_j\lambda_j\int_\Om f(u_j)\psi
=\lambda_*\int_\Om f(u_*)\psi.
\end{align*}
The convergence in $C^1$ and the boundary condition give $u_*\in W^{1,p}_0(\Om)$.
If the full sequence failed to converge in $C^1$, a subsequence would stay a fixed positive distance from $u_*$ in that norm. The same compactness argument gives a further subsequence converging to $u_*$, a contradiction. The uniform H\"older bound on the gradients passes to the limit by fixing two points and taking the limit in the difference estimate.
\end{proof}

\section{Interior separation by localized stability tests}\label{sec:proof1}
\subsection{The localized equation and stability tests}

In Lemma~\ref{lem:master} both tests vanish on the boundary. In the interior we multiply each test by a cutoff. Differentiating the cutoff gives two error terms. We bound each by a multiple of $D$ and a small fraction of $E$.
\nopagebreak[4]
\begin{lemma}[Localized equation and stability inequalities]\label{lem:localized}

Let $p\geq2$, $h=g^a$, and $H'=h'^2$, with the scalar data of Lemma~\ref{lem:coercivity}. For a fixed cutoff $0\le\zeta\le1$ in $C_c^\infty(B_1)$ and integer $M\geq p$, put
\[
E=\int h'^2|\nabla u|^p\zeta^M,\quad
D=\int g^{e_a}\zeta^{M-p}|\nabla\zeta|^p,\quad
T=\int|\nabla u|^{p-2}h^2\zeta^{M-2}|\nabla\zeta|^2.
\]
For a regular stable solution of $-\Delta_pu=f(u)$, inequalities \eqref{eq:Eestimate}, \eqref{eq:localizedstability}, and \eqref{eq:Testimate} hold for every small positive parameter appearing there. Constants depend on the fixed scalar data and cutoff, not on the solution's separation gap.
\end{lemma}
\begin{proof}
All integrals in this section are over $B_1$ unless indicated otherwise. We take $\zeta\in C_c^\infty(B_1)$ with $0\le\zeta\le1$. On its support the functions $h,H$ and their derivatives are bounded for the solution under consideration. Because $M/2\ge1$, both cutoff powers have bounded derivatives. Thus the equation test belongs to $W^{1,p}_0$, and the stability test can be approximated in $W^{1,2}$ on a compact subdomain where $A_u$ and $f'(u)$ are bounded.
First take $\lambda=1$. Fix $a,\gamma_0$ satisfying \eqref{eq:a}, let $h=g^a$, $H'=h'^2$, and choose $0\leq\zeta\leq1$ supported in $B_1$, equal to one on $B_{3/4}$. Let $M\geq p$ be an integer to be fixed. Define
\[
E=\int h'^2|\nabla u|^p\zeta^M,\qquad J=\int g^{r_a}\zeta^M,
\qquad D=\int g^{e_a}\zeta^{M-p}|\nabla\zeta|^p,
\]
where scalar functions are evaluated at $u$. Test the equation with $H(u)\zeta^M$. Its gradient is
\[
h'^2\nabla u\zeta^M+MH\zeta^{M-1}\nabla\zeta,
\]
so
\begin{equation}\label{eq:localizedPDE}
E=\int fH\zeta^M-M\int H|\nabla u|^{p-2}\nabla u\cdot\nabla\zeta\,\zeta^{M-1}.
\end{equation}
The absolute cross-term density, apart from $M$, factors as
\[
\bigl(h'^2|\nabla u|^p\zeta^M\bigr)^{(p-1)/p}
\left(\frac{H^p}{h'^{2(p-1)}}\zeta^{M-p}|\nabla\zeta|^p\right)^{1/p}.
\]
Young's inequality and \eqref{eq:weights} imply
\begin{equation}\label{eq:Eestimate}
(1-\eps)E\leq\int fH\zeta^M+C_\eps D.
\end{equation}
Now test stability with $\xi=h(u)\zeta^{M/2}$, whose gradient is
\[
\nabla\xi=h'\nabla u\zeta^{M/2}+\frac M2h\zeta^{M/2-1}\nabla\zeta.
\]
For the positive quadratic form associated with $A_u$,
\[
A_u(X+Y)\cdot(X+Y)\leq(1+\eps)A_uX\cdot X+C_\eps A_uY\cdot Y.
\]
The first term is exactly $(p-1)h'^2|\nabla u|^p\zeta^M$. The matrix upper bound \eqref{eq:eigen}, with maximum $p-1$ for $p\geq2$, gives
\begin{equation}\label{eq:localizedstability}
\int f'h^2\zeta^M\leq(p-1)(1+\eps)E+C_\eps T,
\quad T=\int|\nabla u|^{p-2}h^2\zeta^{M-2}|\nabla\zeta|^2.
\end{equation}
If $p=2$, $T\leq CD$ directly by \eqref{eq:weights}. If $p>2$, its density factors as
\[
\bigl(h'^2|\nabla u|^p\zeta^M\bigr)^{(p-2)/p}
\left(\frac{h^p}{h'^{p-2}}\zeta^{M-p}|\nabla\zeta|^p\right)^{2/p}.
\]
The $h'$ powers cancel and the $\zeta$ powers sum to $M-2$. Therefore
\begin{equation}\label{eq:Testimate}
T\leq\eta E+C_\eta D
\end{equation}
for every $\eta>0$.
\end{proof}

\subsection{Coercivity and cutoff absorption}

We choose the power of the cutoff first. This makes the error grow more slowly than the integral we want to bound. We can then choose the small parameters in the two tests without losing the positive coefficient in \eqref{eq:coercivity}.
\nopagebreak[4]
\begin{lemma}[Localized reaction and gradient moments under a weak quotient condition]\label{lem:localintegrability}

Let $p\ge2$ and assume the scalar hypotheses preceding Lemma~\ref{lem:gtail}, with $\underline\gamma>(p-2)/(p-1)$. For every $k<K_p(\underline\gamma)$ sufficiently close to $K_p(\underline\gamma)$, every regular fully stable solution of $-\Delta_p u=\lambda f(u)$ in $B_1$, $0\le u<1$, with $0<\lambda_0\le\lambda\le\lambda_1$, satisfies
\[
\int_{B_{3/4}}(X+Y)\dd x\le C,\qquad X,Y\ \text{as in \eqref{eq:pair}}.
\]
The bound depends only on $n,p,f,k,\lambda_0,\lambda_1$. No boundary values are required.
\end{lemma}
\begin{proof}
Put $a=k/2$. The roots of $(p-1)a^2-2a+1-\underline\gamma$ are
\[
 a_\pm=\frac{1\pm\sqrt{2-p+(p-1)\underline\gamma}}{p-1}.
\]
Even when $a_-\ge0$, choosing $a$ just below $a_+$ puts it strictly between the roots and gives $k>2/(p-1)$. By continuity choose
\[
 \frac{p-2}{p-1}<\gamma_0<\underline\gamma,\qquad
 (p-1)a^2<k-1+\gamma_0 .
\]
Lemmas~\ref{lem:gtail} and~\ref{lem:coercivity} apply because $\gamma_0>0$. The exponent gap is
$r_a-e_a=(p-1)\gamma_0-(p-2)>0$. Before fixing any absorption parameter take an integer $M\ge p$ with $M(1-\max\{e_a,0\}/r_a)\ge p$. Fix a cutoff equal to one on $B_{3/4}$. We first show the estimates with $\lambda=1$ and then track both occurrences of the parameter.
Use the notation $E,D,T$ of Lemma~\ref{lem:localized} and set
$J=\int g(u)^{r_a}\zeta^M$, $I=\int f(u)H(u)\zeta^M$. For fixed $M$, substitution first of \eqref{eq:Testimate} and then of \eqref{eq:Eestimate} gives
\begin{align*}
\int f'h^2\zeta^M
&\le [(p-1)(1+\eps)+C_\eps\eta]E+C_\eps C_\eta D\\
&\le \frac{(p-1)(1+\eps)+C_\eps\eta}{1-\eps} I+C_{\eps,\eta,M}D .
\end{align*}
Since $I\ge0$, the displayed coefficient can be increased to any larger $b$ allowed by scalar coercivity. We fix $M$ according to the exponents below before choosing the small parameters.
Since $(p-1)A<1$, choose $p-1<b<1/A$. To specify the order of parameter choices, write $c=p-1>0$ and choose
\[
0<\eps<\min\left\{\frac12,\frac{b-c}{8c}\right\}.
\]
Then $c(1+\eps)/(1-\eps)-c=2c\eps/(1-\eps)<4c\eps<(b-c)/2$. In particular $b(1-\eps)-c(1+\eps)>0$. With the coefficient $C_\eps$ from \eqref{eq:localizedstability}, choose
\[
0<\eta<\frac{b(1-\eps)-c(1+\eps)}{2C_\eps}.
\]
The coefficient of $\int fH\zeta^M$ obtained from \eqref{eq:Eestimate}--\eqref{eq:Testimate} is then strictly less than $b$:
\[
\frac{(p-1)(1+\eps)+C_\eps\eta}{1-\eps}\longrightarrow p-1
\]
in that order of choices. Thus
\[
\int(f'h^2-bfH)\zeta^M\leq CD.
\]
Scalar coercivity yields
\begin{equation}\label{eq:Jestimate}
J\leq C(1+D).
\end{equation}
The exponent difference is $r_a-e_a=\gamma_0+(p-2)(\gamma_0-1)>0$. If $e_a\leq0$, $g^{e_a}\leq1$ and $D$ is bounded. If $e_a>0$, put $\vartheta=e_a/r_a\in(0,1)$ and choose $M\geq p/(1-\vartheta)$. Then
\begin{align*}
D&=\int(g^{r_a}\zeta^M)^\vartheta
\zeta^{M-p-M\vartheta}|\nabla\zeta|^p\\
&\leq J^\vartheta\left(\int\zeta^{M-p/(1-\vartheta)}|\nabla\zeta|^{p/(1-\vartheta)}\right)^{1-\vartheta}
\leq CJ^\vartheta.
\end{align*}
All remaining cutoff powers are nonnegative. Equation \eqref{eq:Jestimate} gives $J\leq C(1+J^\vartheta)$. If $J>2C$, then $J/2\leq CJ^\vartheta$ and $J^{1-\vartheta}\leq2C$; the case $J\leq2C$ is already bounded. We have proved
\begin{equation}\label{eq:localintegrability}
\int_{B_{3/4}}g(u)^{2a+\gamma_0}\dd x\leq C.
\end{equation}
It remains to bound $Y$ and $X$ separately. By \eqref{eq:retained} and the bound on $D$,
\[
 c\int Y\zeta^M\le C|B_1|+\int(f'h^2-bfH)\zeta^M\le C(1+D)\le C.
\]
Since $E=a^2\int X\zeta^M$, inequality \eqref{eq:Eestimate} gives
\[
 (1-\eps)a^2\int X\zeta^M\le C\int Y\zeta^M+C_\eps D\le C .
\]
Both estimates hold on $B_{3/4}$ because $\zeta=1$ there. For $\lambda_0\le\lambda\le\lambda_1$ the right side of the equation test contains $\lambda fH$ and the potential term contains $\lambda f'h^2$. Thus $\lambda\int(f'h^2-bfH)\zeta^M\le CD$. Division by $\lambda_0$ in the error bound and use of $\lambda_1$ in the energy estimate give the same conclusion uniformly.
\end{proof}

\subsection{From integrability to interior separation}

The last step depends on whether $r>n$ also implies $r>p$.

\begin{proof}[Proof of Theorem~\ref{thm:interior}]
Since $n<K_p(\underline\gamma)+2$, choose $k<K_p(\underline\gamma)$ close enough to the upper endpoint that $n<k+2$ and $k>2/(p-1)$. Lemma~\ref{lem:localintegrability} supplies \eqref{eq:pair} and a choice of $\gamma_0>(p-2)/(p-1)$ on $U=B_{3/4}$. Thus $Q_p(k,n)>n$. Applying Lemma~\ref{lem:gain} with $\sigma=\gamma_0$ gives
\[
 \|f(u)\|_{L^r(U)}\le\|g(u)\|_{L^r(U)}\le C_r,\qquad r>n.
\]
Suppose first that $p\le n$. Then $m=r/p>\max\{1,n/p\}$. Monotonicity gives $0\le F(u)\le uf(u)\le f(u)$, so
\[
 \|F(u)\|_{L^p(U)}\le |U|^{1/p-1/r}C_r,\qquad
 \|\lambda f(u)^p\|_{L^m(U)}\le\lambda_1 C_r^p .
\]
By \eqref{eq:Fsub} and Lemma~\ref{lem:localbound},
\[
 \|F(u)\|_{\infty,B_{1/2}}\le C\left(|U|^{1/p-1/r}C_r+
  (\lambda_1 C_r^p)^{1/(p-1)}\right).
\]
Lemma~\ref{lem:separation} gives a uniform gap. If $p>n$, Lemma~\ref{lem:highp} gives $u\le b<1$ directly and hence $F(u)\le F(b)$. For the normalized equation take $\lambda_0=\lambda_1=1$. All tests are interior, and the bounds pass to pointwise limits by continuity of $F$ on $[0,b]$.
\end{proof}

\section{Dirichlet estimates and reactions of finite logarithmic order}\label{sec:proof2}

For zero boundary data, Lemma~\ref{lem:master} applies directly. There are no derivatives of a spatial cutoff and hence no terms of the form $|\nabla u|^{p-2}|\nabla\zeta|^2$. This is why the composition test also works for $1<p<2$.
\nopagebreak[4]
\begin{lemma}[Uniform global CR integrability]\label{lem:globalintegrability}
Let $p>1$ and let $u$ be a regular stable zero-Dirichlet solution under the reaction assumptions of Theorem~\ref{thm:global}. For every $1\leq r<\mathcal R_p(\underline\gamma)$,
\[
\|f(u)\|_{L^r(\Om)}\leq C_r.
\]
In addition \eqref{eq:pair} holds on $\Om$ for every admissible $a,\gamma_0$ with constants depending on these exponents and $\lambda_1$, uniformly for $0<\lambda\le\lambda_1$.
\end{lemma}
\begin{proof}

Fix $1\le r<\mathcal R_p(\underline\gamma)$. Lemma~\ref{lem:exponents} gives $\gamma_0,a$ with $r_a>r$ and $(p-1)A<1$. Keep $g=f+t+1$ and choose
\[
h(t)=g(t)^a-g(0)^a,\qquad H(t)=\int_0^t a^2g^{2a-2}(g')^2.
\]
The subtraction ensures $h(0)=0$. Lemma~\ref{lem:master} gives
\[
\int\bigl[f'h^2-(p-1)fH\bigr]\leq0.
\]
Since $(p-1)A<1$, Lemma~\ref{lem:coercivity} with $b=p-1$ yields
\[
c\int_\Om g(u)^{2a+\gamma_0}\dd x\leq C|\Om|.
\]
There are no cutoff weights, and \eqref{eq:weights} is not used. Hence this step does not require $p\geq2$. For $1<p<2$, it requires exactly the weighted composition admissibility stated in Definition~\ref{def:stable}.

For any fixed $1\leq r<\mathcal R_p(\underline\gamma)$, choose $1<\gamma_0<\underline\gamma$ and $a$ with $r<2a+\gamma_0$ and \eqref{eq:a}, by the same root calculation as in Lemma~\ref{lem:exponents}. Since $f\leq g$ and $g\geq1$,
\[
f(u)^r\leq g(u)^r\leq g(u)^{2a+\gamma_0}.
\]
Integration of this pointwise inequality gives
\begin{equation}\label{eq:globalintegrability}
\|f(u)\|_{L^r(\Om)}\leq C.
\end{equation}
For the stronger assertion fix any admissible $a,\gamma_0$. By \eqref{eq:master} and \eqref{eq:retained},
\[
 c\int_\Om Y-C|\Om|\le\int_\Om\big(f'h^2-(p-1)fH\big)\le0.
\]
The equation tested with $H(u)$ now yields
\[
 a^2\int_\Om X=\int_\Om h'(u)^2|\nabla u|^p
 =\lambda\int_\Om fH\le C\lambda_1\int_\Om Y\le C .
\]
This proves \eqref{eq:pair} without dividing an error term by $\lambda$.
\end{proof}

\begin{proof}[Proof of Theorem~\ref{thm:global}]
Choose $k<K_p(\underline\gamma)$ sufficiently close to it that $k>2/(p-1)$ and $n<k+2$. With $a=k/2$, choose $1<\gamma_0<\underline\gamma$ so close to $\underline\gamma$ that \eqref{eq:a} holds. Lemma~\ref{lem:globalintegrability} gives \eqref{eq:pair}. For $p\ge2$ apply Lemma~\ref{lem:gain}. For $1<p<2$ take $z=g=f+t+1$ and spatial weight one in Lemma~\ref{lem:weightedGain}. The function $g$ is convex, $f\le g$, and the required moment is precisely $\int_\Omega Y$. Neither step uses a logarithmic growth rate.
In both cases choose $n<r<Q_p(k,n)$. Then $\|f(u)\|_r\le\|g(u)\|_r\le C_r$ uniformly for $0<\lambda\le\lambda_1$. If $p>n$, Lemma~\ref{lem:highp} gives a common gap and hence $F(u)\le F(b)$. For $p\le n$ set $m=r/p>\max\{1,n/p\}$. We have
\[
\left(\int_\Om|\lambda f(u)^p|^m\right)^{1/m}
=\lambda\left(\int_\Om f(u)^r\right)^{p/r}
\le\lambda_1 C_r^p.
\]
For a fixed regular solution, $V=F(u)$ is in $W^{1,p}_0(\Om)$, since $F(0)=0$ and $F'$ is bounded on its range. The chain rule gives
\[
-\Delta_pV\leq\lambda f(u)^p,\qquad
\|\lambda f(u)^p\|_{r/p}\leq\lambda_1\|f(u)\|_r^p\leq C.
\]
Because $r/p>\max\{1,n/p\}$, Lemma~\ref{lem:globalbound} proves $\|F(u)\|_\infty\leq C$. Choosing $b<1$ with $F(b)>C$ proves $\|u\|_\infty<b$.

Suppose now that we have an increasing branch of stable regular solutions. Lemma~\ref{lem:separation} gives the gap at the endpoint, and Lemma~\ref{lem:globalendpoint} gives the equation and boundary condition there. We assume the existence and stability of the branch. In Section~\ref{sec:proof4} we also pass to the limit directly in the radial flux.
\end{proof}

\subsection{Weighted composition estimates beyond the CR range}
For Theorem~\ref{thm:weighted} we first derive the weighted estimate in \cite[(3.30)]{CES}. Working directly with $f$ allows us to include $\gamma\le1$. The constants below are independent of the gap of each solution.

\begin{lemma}[A weighted reaction moment]\label{lem:weightedY}
For $k<K$ sufficiently close to $K$, the solutions in the global part of Theorem~\ref{thm:weighted} satisfy
\[
 \int_\Omega h f(u)^k f'(u)\le C_k,\qquad
 \int_\Omega h f(u)^r\le C_r\quad(1<r<K+\gamma).
\]
If the logarithmic order is a limit, the second estimate holds for $1<r<K+1+1/m$.
\end{lemma}
\begin{proof}
Take $a=k/2$ just below the larger root of $(p-1)a^2-2a+1-\gamma=0$. The discriminant is $4[2-p+(p-1)\gamma]>0$. Choose $\sigma<\gamma$ close enough that
\[
 L=k-1+\sigma>(p-1)a^2>0,\qquad ff''\ge\sigma(f')^2
\]
on a final interval. In particular $f'\ge c f^\sigma$ there, by differentiation of $f'/f^\sigma$. For $\varphi=f^a-f(0)^a$ and $H(t)=\int_0^t(\varphi')^2$, compute
\[
 (f^{k-1}f')'\ge L f^{k-2}(f')^2=(L/a^2)H',
 \qquad H\le (a^2/L)f^{k-1}f'+C .
\]
The additive constant accounts for the initial compact interval. Testing the equation with $H(u)$ and using \eqref{eq:weightedS}, we obtain after dividing by $\lambda>0$
\[
 \int_\Omega h\,[f'\varphi^2-(p-1)fH]\le0 .
\]
Now $\varphi^2/f^k\to1$ and $f/(f^k f')\le C f^{1-k-\sigma}=Cf^{-L}\to0$. Since $(p-1)a^2/L<1$, subtraction gives
\[
 f'\varphi^2-(p-1)fH\ge c f^k f'-C .
\]
Integration proves the first bound. For each $r<K+\gamma$ choose $k,\sigma$ with $r<k+\sigma$ and apply $f'\ge c f^\sigma$.

Suppose now that the logarithmic quotient tends to $m$. For every small $\epsilon>0$ we claim that
\begin{equation}\label{eq:secantgain}
 f'(t)\ge c_\epsilon f(t)^{1+1/m-\epsilon}\quad\text{near one}.
\end{equation}
Choose $0<\theta<1$ and $\delta>0$ so that
$\theta(m+\delta)<m-\delta$ and $\theta/(m+\delta)>1/m-\epsilon$. This is possible by choosing $\theta$ close to one first and then reducing $\delta$. With $d=1-t$ and $s=1-d^\theta<t$, the two-sided logarithmic bounds give
\[
 \frac{f(s)}{f(t)}\le d^{m-\delta-\theta(m+\delta)}\longrightarrow0 .
\]
Convexity on $[s,t]$ and $f(t)\le d^{-(m+\delta)}$ imply
\[
 f'(t)\ge\frac{f(t)-f(s)}{t-s}\ge\tfrac12 f(t)d^{-\theta}
 \ge\tfrac12 f(t)^{1+\theta/(m+\delta)} .
\]
This proves \eqref{eq:secantgain}. Insert it into the first estimate and let $k$ approach $K$ and $\epsilon$ approach zero, always keeping the desired exponent strictly below the threshold.
\end{proof}

\subsection{A scale chosen from the size of a superlevel set}
We next use a lower bound on the growth of $f$ to estimate the size of $\{u>t\}$. This will tell us how to choose the radius in the interior estimate. We need neither boundary values nor the divergence of $F$ at one.

\begin{lemma}[Separation from logarithmic growth]\label{lem:scalegap}
Assume $f(t)\ge c(1-t)^{-\mu}$ near one with $\mu>0$, and $\|f(u)\|_{L^r(U)}\le C$ for $r>1$ such that
\[
 n<\frac{\mu pr}{\mu+p-1}.
\]
For bounded nonnegative weights and bounded parameters, solutions are uniformly separated on every fixed compact subset of $U$. This remains true on a fixed target set whenever a fixed neighborhood of that set lies in $U$.
\end{lemma}
\begin{proof}
For $t$ close to one, set $d=1-t$, $w=(u-t)_+$. Then $0\le w\le d$ and
$|\{u>t\}\cap U|\le C d^{\mu r}$. Testing the equation against a nonnegative test times $\min\{1,(u-t)_+/\varepsilon\}$ and dropping the nonnegative derivative term gives, in the limit,
$-\Delta_p w\le\lambda h f(u)\mathbf1_{\{u>t\}}$. Since $r>n/p$, scaling Lemma~\ref{lem:localbound} from the unit ball to $B_R(x)\subset U$ yields
\[
 w(x)\le C R^{-n/p}d^{1+\mu r/p}
 + C R^{(p-n/r)/(p-1)} .
\]
Here the scaled source has norm at most $CR^{p-n/r}$. If $u_j(x_j)\to1$ on the target set, choose $d_j=2(1-u_j(x_j))$, $t_j=1-d_j$ and $R_j=L d_j^{\mu r/n}$. For each fixed $L$ these balls eventually lie in $U$. Dividing by $d_j$ gives
\[
 \tfrac12\le C L^{-n/p}
 + C L^{(p-n/r)/(p-1)}
 d_j^{[\mu pr-n(\mu+p-1)]/[n(p-1)]}.
\]
First make the first term less than $1/4$ by fixing $L$ large. The second term tends to zero by hypothesis, a contradiction.
\end{proof}

\begin{proof}[Proof of Theorem~\ref{thm:weighted}]
\emph{Step 1. The exponent required for separation.}
Write $p'=p/(p-1)$ and $Q_*=\lim_{k\uparrow K} Q_p(k,n)$. We first check that
\begin{equation}\label{eq:targetQ}
 n<N_1\quad\Longrightarrow\quad Q_*>\max\left\{1,\frac{n(m+p-1)}{mp}\right\}.
\end{equation}
If $n\le p'$ this follows from \eqref{eq:Qk}. Otherwise $K>2/(p-1)$ gives $(p-1)K+p-2>p$, hence $Q_*>1$. Multiplying by the positive denominators gives
\begin{align*}
 Q_*>\frac{n(m+p-1)}{mp}
 &\iff (n(p-1)-p)(m+p-1)<mp((p-1)K+p-2)\\
 &\iff n(p-1)(m+p-1)<p(p-1)(mK+m+1)\\
 &\iff n<N_1 .
\end{align*}
Under $n<N_1$, choose $k<K$ sufficiently close to $K$ and then fix
\[
 \max\{1,n(m+p-1)/(mp)\}<r<Q_p(k,n).
\]
The inequality for $r$ is strict. We may therefore choose $0<\mu<m$ close enough to $m$ that $n<\mu pr/(\mu+p-1)$. By the definition of $m$, $f(t)\ge(1-t)^{-\mu}$ near one. This is the only estimate on the logarithmic growth rate needed in this step.

\medskip
\emph{Step 2. Interior solutions.}
We use full stability since the spatial cutoff need not be constant on a level set of $u$. For $p\ge2$ the hypothesis $\gamma>(p-2)/(p-1)$ permits Lemma~\ref{lem:localintegrability} with $\underline\gamma=\gamma$ and the $k$ just chosen. It gives $X,Y$ in \eqref{eq:pair} on $B_{3/4}$. In its proof $\gamma_0$ satisfies $\gamma_0>(p-2)/(p-1)$, so Lemma~\ref{lem:gain} gives
\[
 \|f(u)\|_{L^r(B_{3/4})}\le\|g(u)\|_{L^r(B_{3/4})}\le C_r .
\]
Apply Lemma~\ref{lem:scalegap} with this $r$, the above $\mu$ and target $B_{1/2}$. This proves part (i), including when only the lower logarithmic order is known.

\medskip
\emph{Step 3. Weighted reaction bounds for the Dirichlet problem.}
We prove $\int_\Omega h f(u)^r\le C$ for some $r>\max\{1,n(m+p-1)/(mp)\}$. In each case choose $\mu$ after fixing $r$.

For $1<p\le2$ take $z=f$ in Lemma~\ref{lem:weightedGain}. Lemma~\ref{lem:weightedY} supplies its hypothesis, so the unweighted $L^r$ estimate follows with the $k,r$ of Step 1. Boundedness of $h$ gives the weighted assertion.

For $p>2$ and $n<N_0$, choose $r$ between $\max\{1,n(m+p-1)/(mp)\}$ and $K+\gamma$. The interval is nonempty because $K+\gamma>1$ and $n<N_0$. Lemma~\ref{lem:weightedY} gives the claim. If the logarithmic quotient converges and $n<N_1$, the same lemma instead permits any $r<K+1+1/m$ above the required lower bound.

Finally let $p>2$, $h\ge h_0>0$ almost everywhere and $n<N_1$. We justify explicitly the passage to unweighted moments. With $k=2a$ as in Step 1, the proof of Lemma~\ref{lem:weightedY} gives
\[
 H(t)\le C f(t)^{k-1}f'(t)+C,\qquad f(t)H(t)\le C(1+f(t)^k f'(t)).
\]
For the second inequality use $f^{k-1}f'\ge c f^{k-1+\sigma}\to\infty$ on the tail. Testing with $H(u)$ gives
\begin{align*}
 a^2\int_\Omega f^{k-2}(f')^2|\nabla u|^p
 &=\lambda\int_\Omega h fH\le C,\\
 \int_\Omega f^kf'&\le h_0^{-1}\int_\Omega h f^kf'\le C.
\end{align*}
To accommodate flat parts of $f$, also test by $u$ to obtain $\int|\nabla u|^p\le C$ using $f\le C(1+f^kf')$. On the tail $g/f$ and $g'/f'$ are bounded above and below by positive constants since $\sigma>(p-2)/(p-1)>0$. On the initial interval $X\le C|\nabla u|^p$ and $Y\le C$. Thus \eqref{eq:pair} holds for $g$. Lemma~\ref{lem:gain} and $h\in L^\infty$ yield the required estimate. This last transfer uses the global lower bound on $h$ only in this subcase.

\emph{Step 4. Global estimate when $p\le n$.}
The logarithmic transformation of \cite[(3.38)]{CES} avoids a lower bound on the weight near the boundary. For $W=-\log(1-u)$, Lemma~\ref{lem:chain} yields
\[
 -\Delta_p W\le \lambda h f(u)(1-u)^{1-p}
 \le C h f(u)^{1+(p-1)/\mu}.
\]
The inequality extends to the initial compact interval since $f(0)>0$. With $q=r\mu/(\mu+p-1)>n/p\ge1$,
\[
 \int_\Omega (h f(u)^{1+(p-1)/\mu})^q
 \le \|h\|_\infty^{q-1}\int_\Omega h f(u)^r\le C.
\]
Each regular solution gives $W\in W^{1,p}_0(\Omega)$. Lemma~\ref{lem:globalbound} implies $W\le C$, hence $u\le1-e^{-C}$.

\emph{Step 5. Global estimate when $p>n$.}
Testing by $u$ and applying H\"older's inequality with measure $h\dd x$ gives
\[
 \int_\Omega|\nabla u|^p
 \le\lambda_1\left(\int_\Omega h f(u)^r\right)^{1/r}
 \left(\int_\Omega h\right)^{1-1/r}\le C .
\]
Morrey's inequality for the zero extension yields
$u(x)\le C\,\mathrm{dist}(x,\partial\Omega)^{1-n/p}$.
Choose $\rho>0$ so that $u\le1/2$ whenever $\mathrm{dist}(x,\partial\Omega)\le2\rho$. In $U=\{x\in\Omega:\mathrm{dist}(x,\partial\Omega)>\rho\}$ the weight has a positive essential lower bound, hence $\int_U f(u)^r\le C_\rho$. Apply Lemma~\ref{lem:scalegap} on the set of points at distance at least $2\rho$ from the boundary. Together with the collar estimate this gives the global gap.

The two boundary arguments establish part (ii). In particular all constants are uniform as $\lambda\downarrow0$ for a fixed weight.

\end{proof}

\section{Radial separation from a weighted derivative estimate}\label{sec:proof3}
Here only $f\geq0$, $f\in C^1([0,1))$, $F(1)=\infty$, radial stability, and the stated solution-class hypotheses are used. Write $u(x)=v(r)$ and first set $\lambda=1$.

\subsection{The flux and outer-annulus slope}

We want to estimate the displacement at the center from the slope at the boundary. We begin with the outer annulus, where the cutoff will vary. Here we only use $f\ge0$.
\nopagebreak[4]
\begin{lemma}[Radial flux and annular control]\label{lem:flux}

For an admissible radial solution, set $w=-v'$ and $G=r^{n-1}w^{p-1}$. Then \eqref{eq:flux} holds, $G$ is nondecreasing, and \eqref{eq:annularslope} bounds the outer-annulus slope by $w(1)$. Positive reactions force strict decrease for regular solutions.
\end{lemma}
\begin{proof}
The zero solution satisfies the slope and moment bounds directly. For a nonzero solution take a radial test $\psi(x)=\varphi(|x|)$ supported on an annulus. Since $\nabla u=v'e_r$ and $\nabla\psi=\varphi'e_r$, division by $|\mathbb S^{n-1}|$ in \eqref{eq:weak} gives
\[
\int_0^1 r^{n-1}|v'|^{p-2}v'\varphi'\dd r
=\int_0^1 r^{n-1}f(v)\varphi\dd r .
\]
This identifies the distributional derivative of the signed flux. Its right side is continuous away from zero. Integrating first over $[\rho,r]$ gives $G(r)-G(\rho)=\int_\rho^r t^{n-1}f(v(t))\dd t$. As $\rho\downarrow0$, the left side tends to $G(r)$ and the integrals increase, so their limit is finite even in the punctured class.
The radial equation is
\begin{equation}\label{eq:radialODE}
-\left(r^{n-1}|v'|^{p-2}v'\right)'=r^{n-1}f(v).
\end{equation}
For regular solutions the origin flux is zero; for the second solution class it is an explicit hypothesis. Put $w=-v'>0$ and $G(r)=r^{n-1}w(r)^{p-1}$. Integrating gives
\begin{equation}\label{eq:flux}
G(r)=\int_0^r t^{n-1}f(v(t))\dd t,\qquad G'(r)=r^{n-1}f(v(r))\geq0.
\end{equation}
In particular $G(r)\leq G(1)=w(1)^{p-1}$ for $r\leq1$, so
\[
w(r)\leq r^{-(n-1)/(p-1)}w(1).
\]
Taking the $p$th power on the outer annulus yields
\begin{equation}\label{eq:annularslope}
w(r)^p\leq2^{p(n-1)/(p-1)}w(1)^p\qquad(1/2\leq r\leq1).
\end{equation}
If $f>0$, \eqref{eq:flux} also shows that $v'<0$ for $r>0$ automatically for regular radial solutions.
\end{proof}

\subsection{Differentiating the equation and using stability}
We follow the argument of \cite[Lemmas 2.2 and 2.3]{CCS} on each annulus. As in the semilinear problem studied in \cite{PV}, we keep the boundary slope in the estimate for the primitive.

The bound from the flux becomes weaker as $r$ approaches zero. To control the slope near the center, we differentiate the radial equation and test stability with $v'\eta$. The terms involving $f'(v)$ cancel, so no growth condition on $f'$ is needed.
\nopagebreak[4]
\begin{lemma}[Radial geometric stability inequality]\label{lem:radialgeometric}

For a strictly decreasing radial stable solution, every Lipschitz $\eta$ compactly supported in $(0,1)$ satisfies \eqref{eq:geometric}. The conclusion requires no sign condition on $f'$.
\end{lemma}
\begin{proof}
On $[a,b]\subset(0,1)$, strict negativity of $v'$ gives $\min_{[a,b]}|v'|>0$. The signed flux is $C^1$ by \eqref{eq:radialODE}. Its inversion is smooth away from zero, hence $v'$ is $C^1$ there. Now $f(v)$ is $C^1$ and the same argument gives a $C^2$ flux and $v'\in C^2$. This justifies the differentiation below also for $1<p<2$.
Set $z=v'$. On annuli where $z<0$, expansion of \eqref{eq:radialODE} gives
\[
-(p-1)|v'|^{p-2}v''-\frac{n-1}{r}|v'|^{p-2}v'=f(v).
\]

Define $B(z)=|z|^{p-2}z$, so $B'(z)=(p-1)|z|^{p-2}$ for $z\neq0$. The equation is $-(B(z))'-(n-1)B(z)/r=f(v)$. Its derivative is
\[
-(B'(z)z')'-\frac{n-1}{r}B'(z)z'
+\frac{n-1}{r^2}B(z)=f'(v)z.
\]
The sign of the third term comes from differentiating $1/r$, whose derivative is $-1/r^2$, together with the existing minus sign. Multiplying by $r^{n-1}$ and using
\[
\left(r^{n-1}B'(z)z'\right)'
=r^{n-1}(B'(z)z')'+(n-1)r^{n-2}B'(z)z'
\]
combines the first two terms into one derivative. This gives precisely
\begin{equation}\label{eq:linearizedradial}
-\left((p-1)r^{n-1}|z|^{p-2}z'\right)'
+(n-1)r^{n-3}|z|^{p-2}z=r^{n-1}f'(v)z.
\end{equation}
Multiply by $z\eta^2$, where $\eta$ has annular support, and integrate by parts.
Here $(z\eta^2)'=z'\eta^2+2z\eta\eta'$. Therefore the negative divergence term contributes
\[
\int (p-1)r^{n-1}|z|^{p-2}z'(z\eta^2)'
=(p-1)\int r^{n-1}|z|^{p-2}(z'^2\eta^2+2z'z\eta\eta'),
\]
with zero boundary term because the test has annular support. The remaining zeroth-order term contributes $(n-1)\int r^{n-3}|z|^p\eta^2$. Thus
\begin{align*}
\int f'(v)z^2\eta^2r^{n-1}
={}&(p-1)\int r^{n-1}|z|^{p-2}\bigl(z'^2\eta^2+2z'z\eta\eta'\bigr)\\
&+(n-1)\int r^{n-3}|z|^p\eta^2.
\end{align*}
Radial stability with $\xi=z\eta$ has on its right side
\[
(p-1)\int r^{n-1}|z|^{p-2}\bigl(z'^2\eta^2+2z'z\eta\eta'+z^2\eta'^2\bigr).
\]
Subtracting the preceding identity cancels both the first and cross terms, as well as the potential. Thus
\begin{equation}\label{eq:geometric}
(n-1)\int_0^1 r^{n-3}w^p\eta^2\dd r
\leq(p-1)\int_0^1r^{n-1}w^p\eta'^2\dd r.
\end{equation}
There is no assumption on the sign of $f'$, because its contribution cancelled exactly. Piecewise Lipschitz tests with annular support follow by approximation.
\end{proof}

\subsection{The moment estimate for regular solutions}

The radial energy identity involves $w^p/r$. To obtain this integrand from \eqref{eq:geometric}, we need $r^{n-3}\eta^2=r^{-1}$ near zero. We first consider regular solutions, for which the flux gives a bound on the error from the inner cutoff.
\nopagebreak[4]
\begin{lemma}[Radial moment for regular solutions]\label{lem:regularmoment}

If $\kappa=n-1-(p-1)(n-2)^2/4>0$, every regular solution in Definition~\ref{def:radialclass} satisfies \eqref{eq:fullmoment}, with constant depending only on $n,p$. The origin cutoff used in its proof is justified separately for each solution.
\end{lemma}
\begin{proof}
To see how the weight is chosen, use $r^{-\alpha}$ on an interval without cutoffs. The left weight in \eqref{eq:geometric} becomes $r^{n-3-2\alpha}$ and the right weight is $\alpha^2r^{n-3-2\alpha}$. Matching the energy weight $r^{-1}$ requires $n-3-2\alpha=-1$.
Let
\begin{equation}\label{eq:alpha}
\alpha=\frac{n-2}{2},\qquad\kappa=n-1-(p-1)\alpha^2>0.
\end{equation}
Choose a Lipschitz cutoff $\chi=1$ on $[0,1/2]$, $\chi=0$ on $[3/4,1]$, with bounded derivative, and use $\eta=r^{-\alpha}\chi$. We justify its singular origin first. For a fixed regular solution $f(v)$ is bounded. Equation \eqref{eq:flux} gives
\[
G(r)\leq Cr^n,\qquad w(r)^{p-1}=r^{1-n}G(r)\leq Cr,
\qquad w(r)^p\leq Cr^{p/(p-1)}.
\]

Let $\rho_\eps=0$ on $(0,\eps)$ and $\rho_\eps=1$ for $r\geq2\eps$, with $|\rho_\eps'|\leq C/\eps$. For $\eta_\eps=\rho_\eps r^{-\alpha}\chi$,
\[
\eta_\eps'=\rho_\eps\left(-\alpha r^{-\alpha-1}\chi+r^{-\alpha}\chi'\right)
+\rho_\eps'r^{-\alpha}\chi.
\]
On its transition annulus $r\in(\eps,2\eps)$, the squared derivative is bounded by $C\eps^{-2\alpha-2}$. The left density is bounded by the same factor times $r^{n-1}w^p$. Hence all inner-error contributions have the bound
\begin{align*}
C\eps^{-2\alpha-2}\int_\eps^{2\eps}r^{n-1}w^p\dd r
&\leq C\eps^{n-2\alpha-2+p/(p-1)}\\
&=C\eps^{p/(p-1)}\longrightarrow0,
\end{align*}
since $2\alpha=n-2$. Thus the formal test is justified for every regular solution before taking uniform estimates.

Its derivative is $\eta'=-\alpha r^{-\alpha-1}\chi+r^{-\alpha}\chi'$. For $\delta>0$,
\[
\eta'^2\leq(1+\delta)\alpha^2r^{-2\alpha-2}\chi^2+C_\delta r^{-2\alpha}\chi'^2.
\]
Using $n-3-2\alpha=-1$ and $n-1-2\alpha=1$ in \eqref{eq:geometric}, we obtain
\begin{align*}
\bigl[n-1-(p-1)(1+\delta)\alpha^2\bigr]
\int_0^1\frac{w^p}{r}\chi^2\dd r
\leq C_{p,\delta}\int_{1/2}^{3/4}r w^p\chi'^2\dd r.
\end{align*}
For $\alpha>0$ choose $\delta$ so that the bracket is at least $\kappa/2$; for $\alpha=0$ it is already $n-1$.
One explicit choice when $\alpha>0$ is $\delta=\kappa/[2(p-1)\alpha^2]$, since
\[
n-1-(p-1)(1+\delta)\alpha^2
=\kappa-(p-1)\delta\alpha^2=\kappa/2.
\]
After dividing by this positive coefficient and using $\chi=1$ on $(0,1/2)$, we obtain
\begin{equation}\label{eq:moment}
\int_0^{1/2}\frac{w(r)^p}{r}\dd r
\leq C_{n,p}\int_{1/2}^{3/4}w(r)^p\dd r\leq C_{n,p}w(1)^p.
\end{equation}
The last inequality is \eqref{eq:annularslope}. On the remaining interval,
\[
\int_{1/2}^1\frac{w^p}{r}\dd r\leq2\int_{1/2}^1w^p\dd r\leq C_{n,p}w(1)^p.
\]
Combining these bounds proves
\begin{equation}\label{eq:fullmoment}
\int_0^1\frac{w(r)^p}{r}\dd r\leq C_{n,p}w(1)^p.
\end{equation}
\end{proof}

\subsection{The punctured-energy origin test when \texorpdfstring{$n\geq p$}{n at least p}}

For a solution on the punctured ball, we do not yet know whether $f(v)$ stays bounded near zero. We therefore replace the singular test by a linear function on a small interval. The sign of the resulting term depends on $n-p$.
\nopagebreak[4]
\begin{lemma}[Radial moment for punctured energy solutions]\label{lem:energymoment}

Suppose $n\geq p$, $\kappa>0$, and $u$ belongs to the second class of Definition~\ref{def:radialclass}. Then \eqref{eq:fullmoment} holds with the same type of constant as in Lemma~\ref{lem:regularmoment}. Finite energy suffices to remove the inner test cutoff before taking the moment limit.
\end{lemma}
\begin{proof}
We take the limits in two steps. First we fix $\eps$ and remove an inner cutoff at scale $\rho$. Only then do we let $\eps$ tend to zero.
For $\eps>0$ set
\[
\eta_\eps(r)=\begin{cases}
\eps^{-\alpha-1}r,&0<r<\eps,\\
r^{-\alpha},&\eps\leq r\leq1/2,
\end{cases}
\]
with the previous outer cutoff for $r>1/2$. To use \eqref{eq:geometric}, first multiply by a cutoff vanishing on $(0,\rho)$ and equal to one after $2\rho$, where $\rho<\eps/2$. The new inner error is bounded by
\[
C\eps^{-2\alpha-2}\int_\rho^{2\rho}r^{n-1}w(r)^p\dd r\longrightarrow0
\]
as $\rho\downarrow0$, by finite energy.
If $\theta_\rho$ is this inner cutoff, then on $(\rho,2\rho)$
\[
|\eta_\eps\theta_\rho'|
\leq C\eps^{-\alpha-1}\frac r\rho\leq C\eps^{-\alpha-1},
\qquad |\eta_\eps'\theta_\rho|\leq\eps^{-\alpha-1}.
\]
Multiplying their squared bounds by $r^{n-1}w^p$ gives exactly the preceding error. Absolute continuity of the integral of $r^{n-1}w^p$ makes it tend to zero for fixed $\eps$. After removing $\rho$, on $0<r<\eps$ the two densities differ by
\begin{align*}
&\bigl[(n-1)-(p-1)\bigr]\eps^{-2\alpha-2}r^{n-1}w^p\\
&\hspace{25mm}=(n-p)\eps^{-2\alpha-2}r^{n-1}w^p\geq0.
\end{align*}
It can be discarded when $n\geq p$. On $(\eps,1/2)$ the coefficient is $\kappa$ and the weight is $1/r$; all outer-annulus terms are bounded. Consequently
\[
\kappa\int_\eps^{1/2}\frac{w^p}{r}\dd r\leq C\int_{1/2}^{3/4}w^p\dd r.
\]
Let $\eps\downarrow0$ and apply monotone convergence, followed by \eqref{eq:annularslope}. This proves \eqref{eq:fullmoment} for the second solution class. The sign $n-p\geq0$ is why this direct argument is not claimed for all punctured energy solutions when $p>n$.
\end{proof}

\subsection{The radial energy identity and separation}

Multiplying the radial equation by $v'$ relates the integral of $w^p/r$ to the change in $F(v)$ between two radii. We keep the inner radius positive until we have ruled out contact at the center.
\nopagebreak[4]
\begin{lemma}[Radial energy identity and primitive estimate]\label{lem:radialenergy}

For an admissible radial solution, \eqref{eq:radialenergy} holds for $0<\rho<1$. If \eqref{eq:fullmoment} is available, then $M=\|u\|_\infty<1$, \eqref{eq:radialenergylimit} holds, and the two-sided bound \eqref{eq:radialbound} follows.
\end{lemma}
\begin{proof}
Work first on $[\rho,1]$, where the slope is finite. The radial flux has a finite boundary limit by \eqref{eq:flux} and boundedness of $f(v)$ near $r=1$. Thus one may integrate up to $1$ by first stopping at $1-\delta$ and then sending $\delta\downarrow0$.
Multiply the expanded radial equation by $v'$:
\begin{align*}
f(v)v'
&=-(p-1)|v'|^{p-2}v''v'-\frac{n-1}{r}|v'|^p\\
&=-\frac{\mathrm d}{\mathrm dr}\left(\frac{p-1}{p}|v'|^p\right)-\frac{n-1}{r}|v'|^p.
\end{align*}
The derivative coefficient follows from $(|v'|^p)'=p|v'|^{p-2}v'v''$, while $(F(v))'=f(v)v'$.
Set $K(r)=(p-1)|v'(r)|^p/p$. Then
\[
\frac{\mathrm d}{\mathrm dr}\bigl(F(v(r))+K(r)\bigr)
=-\frac{n-1}{r}w(r)^p.
\]
The fundamental theorem of calculus on $[\rho,1]$ gives
\[
F(v(1))+K(1)-F(v(\rho))-K(\rho)
=-(n-1)\int_\rho^1\frac{w(r)^p}{r}\dd r.
\]
Since $F(v(1))=0$, solving for $F(v(\rho))$ gives
\begin{equation}\label{eq:radialenergy}
F(v(\rho))=\frac{p-1}{p}\bigl(w(1)^p-w(\rho)^p\bigr)
+(n-1)\int_\rho^1\frac{w(r)^p}{r}\dd r.
\end{equation}
Discard only the nonpositive term $-(p-1)w(\rho)^p/p$ and use \eqref{eq:fullmoment}:
\[
F(v(\rho))\leq\left(\frac{p-1}{p}+C_{n,p}(n-1)\right)w(1)^p.
\]
As $\rho\downarrow0$, monotonicity gives $v(\rho)\to M:=\|u\|_\infty$. If $M=1$, then $F(v(\rho))\to\infty$, contrary to the preceding bound. Thus $M<1$ even in the punctured case, where we have made no assumption on the limiting value of $v'$ at zero.

Now $f(v)$ is bounded. Zero flux and \eqref{eq:flux} imply $w(r)\leq Cr^{1/(p-1)}\to0$. We may take the limit in \eqref{eq:radialenergy} with equality:
\begin{equation}\label{eq:radialenergylimit}
F(M)=\frac{p-1}{p}w(1)^p+(n-1)\int_0^1\frac{w(r)^p}{r}\dd r.
\end{equation}
The integral is nonnegative, which gives the lower bound in \eqref{eq:radialbound}. The upper bound follows from \eqref{eq:fullmoment}. For $p=2$ the coefficient of $w(1)^p$ is $1/2$.
\end{proof}

\subsection{The dimension algebra and universal bound}

The estimate still depends on the slope at the boundary. When $f$ is nondecreasing, we can bound this slope by comparing the average of $f(v)$ over concentric balls. We first write the condition $\kappa>0$ in terms of $\mathcal D_p$.
\nopagebreak[4]
\begin{lemma}[Dimension equivalence and universal boundary slope]\label{lem:slopescale}

For $n\geq2$, $\kappa>0$ is equivalent to $n<\mathcal D_p$. If an admissible separated radial solution has nondecreasing reaction, then $w(1)\leq p/(p-1)$ and, when $\kappa>0$, \eqref{eq:universal} holds.
\end{lemma}
\begin{proof}
The polynomial in $x=n-2$ has positive leading coefficient and discriminant $16+16(p-1)=16p$. Its smaller root $2(1-\sqrt p)/(p-1)$ is negative, so on $x\ge0$ only the larger root restricts the dimension.
The condition $\kappa>0$ is $(p-1)(n-2)^2<4(n-1)$. Set $x=n-2\geq0$; then
\[
(p-1)x^2-4x-4<0,\qquad
x<\frac{4+\sqrt{16+16(p-1)}}{2(p-1)}=\frac{2(1+\sqrt p)}{p-1}.
\]
This is exactly \eqref{eq:radialrange}. For $p=2$, $\mathcal D_2=4+2\sqrt2$, so its integer dimensions $n\geq2$ are $2,3,4,5,6$.

Suppose $f$ is nondecreasing. Since $v$ is decreasing, $r\mapsto f(v(r))$ is nonincreasing. From \eqref{eq:flux},
\[
G(r)=\int_0^r t^{n-1}f(v(t))\dd t
\geq f(v(r))\int_0^r t^{n-1}\dd t=\frac{r^n}{n}f(v(r)).
\]
Differentiate the average:
\[
\left(\frac{G(r)}{r^n}\right)'
=\frac{rG'(r)-nG(r)}{r^{n+1}}
=\frac{r^nf(v(r))-nG(r)}{r^{n+1}}\leq0.
\]
Hence $G(r)/r^n\geq G(1)$ and
\[
w(r)^{p-1}=r^{1-n}G(r)\geq rG(1)=r w(1)^{p-1},
\qquad w(r)\geq r^{1/(p-1)}w(1).
\]
Integrate to obtain
\[
1\geq v(0)-v(1)=\int_0^1w(r)\dd r
\geq w(1)\int_0^1r^{1/(p-1)}\dd r=\frac{p-1}{p}w(1).
\]
Thus $w(1)\leq p/(p-1)$, proving \eqref{eq:universal}. For an increasing regular family with bounded boundary slopes the estimate for $F(\|u\|_\infty)$ is uniform; its separation consequence passes to the limit without assuming a singular-origin identity for that limit. 
\end{proof}

\begin{proof}[Proof of Theorem~\ref{thm:radial}]
If $u=0$, both sides of \eqref{eq:radialbound} vanish. Otherwise set $S=w(1)$ and $M=\lim_{r\downarrow0}v(r)$. Since $v$ is decreasing, each value below $M$ is exceeded on a ball of positive measure, and $M=\|u\|_\infty$. By Lemma~\ref{lem:slopescale} we have $\kappa>0$. The geometric inequality of Lemma~\ref{lem:radialgeometric} therefore yields
\[
I:=\int_0^1 w^p\frac{\dd r}{r}\le C_0(n,p) S^p
\]
by Lemma~\ref{lem:regularmoment} for regular solutions and by Lemma~\ref{lem:energymoment} for punctured solutions. The latter argument uses $n\ge p$ only to discard the nonnegative inner contribution.

For each $\rho>0$, \eqref{eq:radialenergy} now gives
$F(v(\rho))\le (p-1)S^p/p+(n-1)I$. The right side is finite, hence $M<1$. Only now does Lemma~\ref{lem:radialenergy} permit us to set the limiting center slope equal to zero. Thus
\[
\frac{p-1}{p}S^p\le F(M)=\frac{p-1}{p}S^p+(n-1)I
\le\left(\frac{p-1}{p}+(n-1)C_0\right)S^p .
\]
For nondecreasing $f$, substitute $S\le p/(p-1)$ from Lemma~\ref{lem:slopescale}. More generally, $S\le S_0$ along a family gives a common gap by choosing $F(b)>C_{n,p}S_0^p$. Passing this bound to the limit uses no equation at the center of the limiting profile.
\end{proof}
\subsection{An explicit singular profile and its exact Hardy test}
\begin{proposition}[A singular solution at and above the Hardy threshold]
For $n\ge2$ and $p>1$, the profile $u_s(x)=1-|x|$ is a weak zero-Dirichlet solution in $B_1$ for $\lambda=1$ and $f(t)=(n-1)/(1-t)$. It is stable on annuli if and only if $n\ge\mathcal D_p$.
\end{proposition}
\begin{proof}
Consider
\[
u_s(x)=1-|x|,\qquad f(t)=\frac{n-1}{1-t},\qquad n\geq2.
\]
For $r>0$, $u_s'=-1$, so
\[
-\Delta_pu_s=-r^{1-n}\frac{\mathrm d}{\mathrm dr}(-r^{n-1})
=\frac{n-1}{r}=f(u_s).
\]
The origin flux is $-r^{n-1}\to0$; the inner boundary term therefore vanishes in the weak equation. The solution is in $W^{1,p}(B_1)$ for every finite $p$ and $F(1)=\infty$, but $u_s(0)=1$.

The potential is $f'(u_s)=(n-1)r^{-2}$. Its linearized gradient energy in polar coordinates is
\[
\int_{\mathbb S^{n-1}}\int_0^1
\left[(p-1)|\partial_r\xi|^2+r^{-2}|\nabla_{\mathbb S^{n-1}}\xi|^2\right]r^{n-1}\dd r\dd\omega.
\]
For radial compactly supported tests away from zero, completing a square gives
\begin{align*}
0&\leq\int_0^1r^{n-1}\left(\xi'+\frac{n-2}{2r}\xi\right)^2\dd r\\
&=\int_0^1r^{n-1}\xi'^2\dd r-\frac{(n-2)^2}{4}\int_0^1r^{n-3}\xi^2\dd r.
\end{align*}
The cross term uses
\[
\int r^{n-2}\xi\xi'\dd r=\frac12\int r^{n-2}(\xi^2)'\dd r
=-\frac{n-2}{2}\int r^{n-3}\xi^2\dd r.
\]
To compute the infimum, fix $0\ne\phi\in C_c^\infty((1,2))$, let $L>1$, $s=-\log r$, and set $\xi_L=r^{-\alpha}\phi(s/L)$, $\alpha=(n-2)/2$. Its support lies in $(e^{-2L},e^{-L})$. Since $\dd s=-\dd r/r$,
\begin{align*}
\int_0^1r^{n-3}\xi_L^2\dd r&=L\int_1^2\phi(t)^2\dd t,\\
\int_0^1r^{n-1}|\xi_L'|^2\dd r
&=L\int_1^2\left(\alpha\phi(t)+L^{-1}\phi'(t)\right)^2\dd t\\
&=L\alpha^2\int_1^2\phi^2\dd t+L^{-1}\int_1^2|\phi'|^2\dd t.
\end{align*}
Indeed $2\int_1^2\phi\phi'=[\phi^2]_1^2=0$. Dividing gives $\alpha^2+L^{-2}\int|\phi'|^2/\int\phi^2\to\alpha^2$, including zero when $n=2$. These radial tests prove necessity. Applying this radial Hardy inequality at every angle and keeping the nonnegative angular energy shows that $u_s$ is stable precisely when
\begin{equation}\label{eq:singularcriterion}
n-1\leq\frac{p-1}{4}(n-2)^2.
\end{equation}
For $n>2$, this is the complementary range $n\geq\mathcal D_p$. Thus the threshold is calibrated by an actual weak zero-boundary singular profile. This does not identify that profile as the extremal solution of its branch for every $p$, and no such claim is made.

\end{proof}
When $n\ge p$ this example belongs to the punctured class and rules out extending its conclusion to $n\ge\mathcal D_p$. When $n<p$ it lies outside that class. The calculation alone does not construct a sequence of regular stable solutions converging to this profile.
\section{Regularity at the extremal parameter in a ball}\label{sec:proof4}
\subsection{Radiality and strict decrease of the minimal branch}

To apply Theorem~\ref{thm:radial} to the branch in Definition~\ref{def:branch}, we need two facts. Minimality gives radial symmetry, and positivity of the reaction gives strict decrease.
\nopagebreak[4]
\begin{lemma}[Radiality and strict decrease of minimal solutions]\label{lem:branchradial}

Every member of the branch in Definition~\ref{def:branch} is radial and strictly decreasing when $f>0$. Its radial representative satisfies \eqref{eq:branchflux}.
\end{lemma}
\begin{proof}
Let $O$ be orthogonal, $T(z)=|z|^{p-2}z$ and $\widetilde\psi(y)=\psi(O^Ty)$. With $y=Ox$, $|\det O|=1$ and $T(O^Tz)=O^TT(z)$, we obtain
\begin{align*}
\int_{B_1}T(\nabla(u_\lambda\circ O))\cdot\nabla\psi
&=\int_{B_1}T(\nabla u_\lambda(y))\cdot\nabla\widetilde\psi(y)\dd y\\
&=\lambda\int_{B_1}f(u_\lambda(y))\widetilde\psi(y)\dd y\\
&=\lambda\int_{B_1}f(u_\lambda(Ox))\psi(x)\dd x .
\end{align*}
Thus $x\mapsto u_\lambda(Ox)$ solves the same Dirichlet problem. By minimality, $u_\lambda(x)\leq u_\lambda(Ox)$.
Applying this inequality to $O^{-1}$ gives
\[
u_\lambda(y)\leq u_\lambda(O^{-1}y)\quad\text{for every }y\in B_1.
\]
Taking $y=Ox$ yields $u_\lambda(Ox)\leq u_\lambda(x)$. Hence $u_\lambda(Ox)=u_\lambda(x)$ for every orthogonal map $O$, and we may write $u_\lambda(x)=v_\lambda(r)$.

Since $f>0$, its flux is
\begin{equation}\label{eq:branchflux}
r^{n-1}(-v_\lambda'(r))^{p-1}
=\lambda\int_0^r t^{n-1}f(v_\lambda(t))\dd t>0\quad(r>0).
\end{equation}
Thus $v_\lambda'<0$. Every approximant lies in the first class of Theorem~\ref{thm:radial}, regardless of whether $p\leq n$.
\end{proof}

\subsection{Uniform separation before passing to the limit}

For the reaction $\lambda f$, the radial estimate bounds $\lambda F(u_\lambda)$. Near $\lambda^*$ we can divide by $\lambda$ without losing uniformity. Monotonicity of the branch then gives the same gap for smaller values of $\lambda$.
\nopagebreak[4]
\begin{lemma}[Uniform separation along the minimal branch]\label{lem:branchseparation}

Under the hypotheses of Corollary~\ref{thm:extremal}, there exists $b<1$ such that $\|u_\lambda\|_\infty\leq b$ for every $0<\lambda<\lambda^*$. The constant follows from \eqref{eq:branchbound} and $\lambda^*>0$.
\end{lemma}
\begin{proof}
Write $M_\lambda=v_\lambda(0)$ and $S_\lambda=-v_\lambda'(1)$. Scaling the reaction multiplies both the source and the potential in the stability inequality by $\lambda$, so the equation and stability hypotheses correspond to the same function $f_\lambda$. Its derivative is $\lambda f'$ and its primitive is $\int_0^t\lambda f(s)\dd s=\lambda F(t)$. In particular the slope estimate is independent of the scaling.
Apply Theorem~\ref{thm:radial} to $f_\lambda=\lambda f$, whose primitive is $F_\lambda=\lambda F$. The universal bound gives
\begin{equation}\label{eq:branchbound}
\lambda F(\|u_\lambda\|_\infty)
\leq C_{n,p}\left(\frac p{p-1}\right)^p=:K_{n,p}.
\end{equation}
For $\lambda\in[\lambda^*/2,\lambda^*)$ this implies
\[
F(\|u_\lambda\|_\infty)\leq\frac{2K_{n,p}}{\lambda^*}.
\]
Choose $b<1$ with $F(b)>2K_{n,p}/\lambda^*$, possible since $F(1)=\infty$. Then $\|u_\lambda\|_\infty<b$ for this interval.
If $0<\lambda<\lambda^*/2$, take $\mu=3\lambda^*/4$. Then $u_\lambda\leq u_\mu\leq b$. Thus the same $b$ works on the whole branch. Taking the supremum at each $x$ gives
\[
0\leq u^*(x)=\sup_{\lambda<\lambda^*}u_\lambda(x)\leq b<1.
\]

\end{proof}

\subsection{Passing the flux, equation, and boundary condition}

Lemma~\ref{lem:globalendpoint} already gives a weak solution at $\lambda^*$. In the ball we can also pass to the limit directly in the flux. This gives the derivative at the center and strong convergence of the gradients.
\nopagebreak[4]
\begin{lemma}[Convergence of a separated radial branch]\label{lem:branchlimit}

Assume $f>0$. If an increasing branch in Definition~\ref{def:branch} is uniformly separated from $1$, its limit belongs to $W^{1,p}_0(B_1)$, is $C^1$ in radial variables including the origin, and solves \eqref{eq:model} weakly at $\lambda=\lambda^*$. In particular it has the usual bounded-reaction regularity. In addition $u_\lambda\to u^*$ strongly in $W^{1,p}_0(B_1)$ as $\lambda\uparrow\lambda^*$.
\end{lemma}
\begin{proof}
Take any sequence $\lambda_j\uparrow\lambda^*$. Since the branch is increasing, every such sequence has the same pointwise limit. We first determine the limiting flux and then integrate to recover the displacement.
A direct radial passage avoids assuming convergence of the gradients. Let $C_f=\max_{0\leq t\leq b}f(t)$. By \eqref{eq:branchflux},
\[
0<-v_\lambda'(r)\leq\left(\frac{\lambda^*C_f}{n}r\right)^{1/(p-1)}.
\]
This is a uniform integrable bound, tending to zero at the origin.
The required domination for the reaction integral is $0\leq t^{n-1}f(v_\lambda(t))\leq C_f t^{n-1}$, and
\[
\int_0^r C_f t^{n-1}\dd t=\frac{C_f}{n}r^n<\infty.
\]
Since $v_\lambda(t)\to v^*(t)$ and $f$ is continuous on the compact interval $[0,b]$, the dominated-convergence theorem gives
\[
\lambda\int_0^r t^{n-1}f(v_\lambda(t))\dd t
\longrightarrow\lambda^*\int_0^r t^{n-1}f(v^*(t))\dd t.
\]
The nonnegative $(p-1)$st-root map is continuous. Applying it to the flux identity, with $r>0$ fixed, proves
\[
-v_\lambda'(r)\longrightarrow w_*(r):=
\left(\lambda^*r^{1-n}\int_0^r t^{n-1}f(v^*(t))\dd t\right)^{1/(p-1)}.
\]
Since $v_\lambda(1)=0$, $v_\lambda(r)=\int_r^1(-v_\lambda'(t))\dd t$. A second dominated-convergence argument gives
\[
v^*(r)=\int_r^1w_*(t)\dd t.
\]
Initially $v^*$ is measurable as a pointwise limit. The integral defining $w_*$ is continuous for $r>0$, so this representation makes $v^*$ continuous and then $C^1$. The bound above extends $w_*$ continuously by $w_*(0)=0$. Thus $v^*\in C^1([0,1])$, $(v^*)'=-w_*$, $(v^*)'(0)=0$, and $v^*(1)=0$. Its flux satisfies
\[
\left(r^{n-1}w_*(r)^{p-1}\right)'=\lambda^*r^{n-1}f(v^*(r)).
\]
We next prove strong convergence to justify the weak equation for arbitrary, possibly nonradial, test functions.

With $C_0=(\lambda^*C_f/n)^{1/(p-1)}$, both $w_\lambda=-v_\lambda'$ and $w_*$ are bounded by $C_0r^{1/(p-1)}$. Consequently
\[
|w_\lambda-w_*|^p\leq2^{p-1}(w_\lambda^p+w_*^p)
\leq2^pC_0^p r^{p/(p-1)}.
\]
The polar-coordinate dominating integral is finite:
\[
\int_0^1r^{n-1+p/(p-1)}\dd r=\frac1{n+p/(p-1)}.
\]
Thus dominated convergence proves
\[
\|\nabla u_\lambda-\nabla u^*\|_{L^p(B_1)}^p
=|\mathbb S^{n-1}|\int_0^1|w_\lambda-w_*|^p r^{n-1}\dd r\longrightarrow0.
\]
Also $|u_\lambda-u^*|^p\leq(2b)^p$ and pointwise convergence gives $u_\lambda\to u^*$ in $L^p(B_1)$. Hence the convergence is strong in $W^{1,p}$, and the zero trace passes to the limit because $W^{1,p}_0(B_1)$ is closed in that norm. The fluxes converge pointwise off the origin and are bounded by $C_0^{p-1}r$. By dominated convergence, for every $\psi\in C_c^\infty(B_1)$,
\[
 \int_{B_1}|\nabla u^*|^{p-2}\nabla u^*\cdot\nabla\psi
 =\lim_{\lambda\uparrow\lambda^*}\lambda\int_{B_1}f(u_\lambda)\psi
 =\lambda^*\int_{B_1} f(u^*)\psi .
\]
The bounded source gives the claimed regularity by \cite{DiBenedetto,Tolksdorf,Lieberman}.
\end{proof}

\begin{proof}[Proof of Corollary~\ref{thm:extremal}]
Choose $\lambda_j\uparrow\lambda^*$ with $\lambda_j\ge\lambda^*/2$. Minimality and positivity give radiality and strict decrease by Lemma~\ref{lem:branchradial}. Stability restricted to radial tests on annuli gives \eqref{eq:radialstable} after cancellation of the sphere measure. Thus each $u_{\lambda_j}$ satisfies all regular-class hypotheses of Theorem~\ref{thm:radial} with reaction $\lambda_j f$.

By Lemma~\ref{lem:branchseparation},
\[
F(u_{\lambda_j}(x))\le F(\|u_{\lambda_j}\|_\infty)
\le K_{n,p}/\lambda_j\le 2K_{n,p}/\lambda^* .
\]
Choosing $F(b)>2K_{n,p}/\lambda^*$ gives $0\le u^*\le b<1$. The reaction is now uniformly bounded. Lemma~\ref{lem:branchlimit} gives strong convergence in $W^{1,p}_0(B_1)$ and identifies the limit as a weak solution at $\lambda^*$. In particular
\[
\|\lambda^* f(u^*)\|_\infty\le \lambda^*\max_{[0,b]}f .
\]
The regularity estimates in \cite{DiBenedetto,Tolksdorf,Lieberman} give $u^*\in C^{1,\alpha}(\overline B_1)$ for some $\alpha>0$. Even for $1<p<2$ we only use stability along the regular branch. We never pass to the limit in the second variation.
\end{proof}

\section*{Declarations}

\noindent\textbf{Funding}\enspace
Jialin Wang was supported by the Jiangxi Provincial Natural Science
Foundation 
(Grant No.~20242BAB26003). Shuijin Zhang was supported by
the Science and Technology Research Project of Jiangxi Provincial
Department of Education (Grant No.~GJJ2401103) and the Special Project
for the Training of Early-Career Young Scientific and Technological
Talents in Jiangxi Province (Grant No.~20252BEJ730255).

\smallskip
\noindent\textbf{Author Contribution}\enspace
Both authors contributed equally to the mathematical analysis,
calculations, and preparation of the manuscript.

\smallskip
\noindent\textbf{Conflict of Interest}\enspace
The authors declare that they have no conflict of interest between
each other.

\smallskip
\noindent\textbf{Data Availability Statement}\enspace
All of the data for the research is included in the manuscript.

\smallskip
\noindent\textbf{Declaration of AI Use}\enspace
Through joint discussions, the authors developed the research ideas,
the proof strategy, and the overall framework of this study.
The authors used artificial intelligence (AI) to assist in deriving
some of the formulas. They take full responsibility for the entire
content of the manuscript.

\end{document}